\documentclass[11pt,a4paper]{article}
\usepackage{amsmath,amssymb,amsthm}
\usepackage{mathtools}
\usepackage{bm}                   %
\usepackage{bbm}                  %
\usepackage{graphicx}
\usepackage{subcaption}
\usepackage{booktabs}
\usepackage{multirow}
\usepackage{xcolor}
\usepackage[numbers,sort&compress]{natbib}  %
\usepackage{doi} %
\usepackage{authblk}             %
\usepackage[title]{appendix}     %
\usepackage{hyperref}
\usepackage{cleveref}
\crefname{appendix}{appendix}{appendices}   %
\Crefname{appendix}{Appendix}{Appendices}
\usepackage{algorithm}
\usepackage{algpseudocode}
\usepackage{microtype}
\usepackage{siunitx}
\usepackage{enumitem}
\usepackage{placeins}            %

\DeclareMathOperator{\tr}{tr}
\DeclareMathOperator{\argmin}{arg\,min}

\newcommand{\R}{\mathbb{R}}

\newcommand{\norm}[1]{\left\lVert #1 \right\rVert}

\newcommand{\dd}{\mathrm{d}}

\newcommand{\chifield}{\chi}            %

\hypersetup{
	colorlinks = true,
	linkcolor  = blue!60!black,
	citecolor  = blue!60!black,  
	urlcolor   = blue!80!black,
}

\usepackage{stmaryrd}            %

\begin{document}

\title{Continuous bilevel optimization for optimal sensor placement in structural health monitoring via adjoint-based sensitivity analysis}

\author[1]{Owais Saleem\thanks{Corresponding author: \href{mailto:saleemo@hsu-hh.de}{saleemo@hsu-hh.de}}}
\author[1]{Tim Suchan}
\author[2]{Volker Schulz}
\author[1]{Kathrin Welker}
\affil[1]{Helmut Schmidt University / University of the Federal Armed Forces Hamburg,
  Faculty of Mechanical and Civil Engineering,
  Holstenhofweg 85, 22043 Hamburg, Germany}
\affil[2]{Trier University, Department of Mathematics, Universitätsring 15, 54296 Trier, Germany}
\date{}

\maketitle

\begin{abstract}
Robust identification of material parameters from vibration measurements is crucial for the structural health monitoring of civil infrastructure such as bridges. The accuracy of this identification critically depends on the spatial placement of a limited number of sensors, which is constrained by economic and practical factors. In this paper, we present a continuous approach for optimal sensor placement that maximizes the information gained for parameter estimation. We formulate the optimal sensor placement problem for a 1D Euler--Bernoulli beam as a bilevel optimization problem. The inner problem identifies the Young's modulus by partial differential equation-constrained optimization from measurements weighted by the sensor density. The outer problem optimizes a sensor density function to minimize the trace of the inverse Fisher information matrix (the A-optimality criterion), which approximates the average variance of the identified parameters; regions where sensors cannot be placed, e.g., because they are inaccessible or occupied by joints or other equipment, are excluded exactly. The key contribution of this paper is the derivation of continuous adjoint-based gradients for both optimization levels and their verification against finite differences. Numerical experiments show how the optimized layouts depend on the location of the damage and on the sensor budget.


\end{abstract}

\section{Introduction}
\label{sec:intro}

Civil infrastructure, such as bridges, undergoes continuous degradation through fatigue, corrosion and material deterioration. Structural health monitoring provides a non-invasive assessment of structural integrity by processing sensor data to identify material properties, detect damage, and estimate remaining useful life (see \cite{FarrarWorden2012,Doebling1998}). A central difficulty in sensor-based parameter identification is the sensor placement problem: The spatial arrangement of a limited number of sensors affects the accuracy of the results, and the combinatorial search over all candidate locations quickly becomes intractable for realistic structures, see, e.g., \cite{YiLi2012}.

In this paper, the problem of optimal sensor placement (OSP) is formulated as a continuous bilevel optimization problem in which a sensor density, i.e., a function $\chifield\colon\Omega\to[0,1]$ on the beam, is the design variable. Instead of selecting a subset of candidate positions, we seek a density that concentrates where the measurements carry the most information about the unknown parameters. This relaxation replaces the combinatorial by a continuous problem, allowing gradient computations via adjoint methods.

A substantial part of the references on OSP in structural dynamics select sensor locations from a finite set of candidates (see, e.g., \cite{Kammer1991,Udwadia1994,PapadimitriouBeck2000,Papadimitriou2004}). As one can see in \cite{YiLi2012}, the number of possible configurations grows combinatorially with the number of candidates. The computational methods developed for this search, with particular attention to evolutionary algorithms, are reviewed in \cite{TanZhang2020}. The effective independence method \cite{Kammer1991} iteratively removes the candidates that contribute least to the linear independence of a set of target mode shapes, and the resulting configuration tends to maximize the determinant of the Fisher information matrix (FIM) of the modal coordinates (the amplitudes $q_i$ of the mode shapes $\phi_i$ in the expansion $w=\sum_iq_i\phi_i$). In \cite{Udwadia1994}, the sensor placement for the identification of physical parameters of dynamic systems is formulated directly in terms of the FIM of these parameters. The works \cite{Papadimitriou2004} and \cite{PapadimitriouBeck2000} instead minimize the information entropy of the identified parameters within a Bayesian framework instead; \cite{Papadimitriou2004} uses an asymptotic estimate of the entropy, valid for large data sets, thus the design can be computed from a nominal structural model before any data are measured. Apart from structural dynamics, in \cite{JoshiBoyd2009} the Boolean selection of a given number of sensors from a finite set of candidate locations is relaxed to weights in $[0,1]$ for a static linear measurement model; this yields a convex log-determinant problem whose optimal value also bounds the performance of every discrete selection. This relaxation of a discrete selection to weights in $[0,1]$ is the finite-dimensional counterpart of the sensor density used here.

The FIM and entropy-based criteria of the so-far discussed works are rooted in the classical theory of optimal experimental design (see \cite{Fedorov1972,AtkinsonDonev1992}), which measures the quality of a design by a scalar function of its information matrix, e.g., the determinant (D-optimality) or the trace of the inverse (A-optimality, used in this paper), and which represents designs as probability measures on the design region rather than only as finite point sets (see \cite{Fedorov1972}); Bayesian counterparts are reviewed in \cite{Chaloner1995}. Constraining the density of such design measures yields sensor-density formulations for the identification of systems governed by partial differential equations (PDEs), see, e.g., \cite{Ucinski2005}. In \cite{Neitzel2019}, the measurement setup is modeled as a positive measure for the estimation of a vector of parameters in an elliptic PDE, which leads to a convex design problem solved in measure space. The FIM-based criteria above rest on a linear-Gaussian approximation, i.e., the parameter-to-observable map is linearized and prior and noise are Gaussian, so that the posterior is Gaussian. In \cite{Huan2013}, the authors avoid this approximation and optimize the expected information gain for nonlinear models. The review \cite{Alexanderian2021} covers optimal experimental design for Bayesian inverse problems governed by PDEs with parameters that are functions (parameter fields), where sensor placements are typically represented by weights on candidate locations that are relaxed to $[0,1]$ and sparsified by penalty methods. For nonlinear problems of this class, the authors of \cite{Alexanderian2016} constrain the A-optimal design problem by the optimality conditions that characterize the maximum a posteriori point and compute the design gradient with adjoint methods, a structure closely related to the bilevel formulation considered in this paper. Similarly, the authors of \cite{Haber2010} weight the data misfit of a Tikhonov-regularized nonlinear inverse problem and choose the weights by minimizing an empirical Bayes-risk estimate, which also leads to a bilevel optimization problem.

Several recent contributions address sensor placement and experimental design problems similar to the one we aim to address. In \cite{Wu2023}, the authors reduce the cost of Bayesian optimal experimental design based on the expected information gain for PDE-governed inverse problems with high-dimensional discretized parameter fields by means of a derivative-informed projected neural network surrogate combined with greedy sensor selection. In \cite{Attia2025}, the authors formulate a robust, worst-case version of A-optimal sensor placement for Bayesian linear inverse problems that hedges against misspecified prior and noise models, whereas we consider the nominal criterion. In \cite{Pathiraja2026}, the authors represent the sensor placement by a probability measure on the domain, with discrete placements as the special case of a mixture of Dirac measures, for continuous-in-time stochastic filtering governed by the Zakai equation, and obtain the derivative of the design utility with respect to this measure from a backward-in-time adjoint equation. The relaxation of the sensor placement and the use of adjoint equations are thus similar to our approach, whereas the underlying problem is a filtering problem rather than a bilevel optimization problem with a parameter identification as the inner problem. Goal-oriented formulations tailor the design to a quantity of interest predicted from the identified parameters rather than to the parameters themselves: The works \cite{Mattuschka2026} and \cite{Madhavan2025} minimize the posterior uncertainty of predicted contaminant concentrations and of an optimal control objective, respectively. Both consider linear Bayesian inverse problems with a finite set of candidate sensor locations, for which the design criterion does not depend on the
measured data or on the solution of the inverse problem.

The present formulation combines (i) a sensor density field defined on the physical domain, (ii) a time-dependent structural-dynamics model, (iii) a bilevel coupling in which the locally A-optimal criterion is evaluated at the parameters identified by the inner problem, and (iv) the gradient of this coupling obtained from tangent linear, first-order adjoint and second-order adjoint equations. To the best of our knowledge, this combination has not been considered before.

The paper is structured as follows. \Cref{sec:formulation} formulates the optimal sensor placement problem as a bilevel problem. Then, the optimization approach, comprising the adjoint-based gradient computation and the inner and outer optimization algorithms, is presented in \cref{sec:optim_approach}. \Cref{sec:results} describes the numerical setup, verifies the derivatives numerically and reports and discusses further numerical results. Finally, \cref{sec:conclusion} summarizes the contributions of this paper and outlines future directions. There are four appendices: Appendices~\ref{app:first_order_adjoint} and \ref{app:second_order_adjoint} give the derivations of the first- and second-order adjoint systems, respectively, \cref{app:comparison_regularization} compares the $L^1$-type regularization with an $L^2$-type regularization, and \cref{app:model_error} studies model error.

\section{Bilevel formulation of optimal sensor placement}
\label{sec:formulation}

This section states the optimal sensor placement problem. \Cref{subsec:beam} introduces the beam model and its weak formulation. \Cref{subsec:measurement} describes the measurements and the identification of the Young's modulus (also simply called the modulus in this manuscript) from them, and \cref{subsec:bilevel} combines both into a bilevel optimization problem for the sensor layout. The beam model gives the displacement for a given modulus, the identification recovers the modulus from measurements weighted by a sensor density, and the bilevel problem chooses the density for which the identified modulus is the most certain.

\subsection{Beam model and weak formulation}
\label{subsec:beam}
We consider an Euler--Bernoulli beam occupying the domain $\Omega=(0,L)$, with length $L>0$ and constant cross-sectional area $A_r>0$, constant second moment of area $I>0$ and mass density $\rho>0$. For $T>0$, let $x\in\Omega$ and $t\in(0,T)$ denote the space and time variables, respectively. To distinguish between derivatives with respect to space and time, we use the following notation throughout this paper:
\[
\dot{(\cdot)} = \frac{\partial {(\cdot)}}{\partial t},\qquad
\ddot{(\cdot)} = \frac{\partial^2 {(\cdot)}}{\partial t^2},\qquad
{(\cdot)}' = \frac{\partial {(\cdot)}}{\partial x},\qquad
{(\cdot)}'' = \frac{\partial^2 {(\cdot)}}{\partial x^2}.
\]
Arguments such as $(x,t)$ are written only in pointwise relations and are omitted for brevity for a function as a whole, e.g., in integrals, function spaces and functionals.
The unknown material property is the spatially varying modulus $E\in BV(\Omega)$ with $0<E_\text{min}\le E(x) \le E_\text{max}$ almost everywhere, which controls the local bending stiffness $E I$. Here, $BV(\Omega)$ denotes the space of functions of bounded variation, i.e., of all $E\in L^1(\Omega)$ whose distributional derivative $E'$ is a finite Radon measure in $\Omega$ \cite{AmbrosioFuscoPallara2000}. It contains the piecewise-constant functions used below to model damage.
In this paper, the modulus is described by $N_p\in\mathbb N$ constant dimensionless parameters $p_k$ relative to a reference modulus $E_\text{ref}>0$, which is the modulus of the healthy beam,
\begin{align}
  E(x)\coloneqq E_\text{ref}\,p(x),\qquad p(x)\coloneqq\sum_{k=1}^{N_p}p_k\,\mathbbm{1}_{\Omega_k}(x),\quad x\in\Omega,
  \label{eq:param}
\end{align}
where $\{\Omega_k\}$ is an arbitrary partition of $\Omega$ into $N_p\in \mathbb{N}$ intervals, $|\Omega_k|$ denotes the length of $\Omega_k$, $\mathbbm{1}_{\Omega_k}$ are the corresponding indicator functions and $\bm{p}=(p_1,\dots,p_{N_p})^\top$. This is a parametrization of the unknown, not a discretization of the displacement and the bending moment introduced below.
The transverse displacement $w\colon\Omega\times(0,T)\to\R$ satisfies the fourth-order initial-boundary value problem
\begin{align}
	\rho A_r \ddot{w}(x,t)
	+
	\left(
	E(x) I  w''(x,t)
	\right)''
	= f(x,t),
	\quad (x,t) \in \Omega \times (0,T),
	\label{eq:strong_4th}
\end{align}
where $f\colon\Omega\times(0,T)\to\R$ is a given transverse load per unit length (a uniform harmonic load in \cref{sec:results}), subject to the boundary conditions of a simply supported beam, specified below, and zero initial conditions $w(x,0) = \dot{w}(x,0) = 0$, $x\in\Omega$. Clearly, the transverse displacement $w$ can also be seen as dependent on $E(x)$, i.e., $w(x, t; E)$; however, we suppress this dependence unless explicitly required.
The weak form of \eqref{eq:strong_4th} contains $\int_\Omega EI\,w''v''\,\dd x$ with test functions $v$, so $w,v\in H^2(\Omega)$, and conforming finite elements for $H^2$ must have continuous first derivatives (in 1D, cubic Hermite elements) \cite{Ciarlet2002}. The mixed form needs only $H^1$, i.e., standard $C^0$ Lagrange elements. Therefore, we adopt
the mixed displacement-moment formulation that reduces the problem to two coupled second-order equations. Introducing the bending moment $M(x,t) = -E(x) I w''(x,t)$, the system becomes
\begin{subequations}
	\label{eq:mixed_strong}
	\begin{align}
		\rho A_r \ddot w (x,t) - M''(x,t)
		&= f(x,t), &&(x,t) \in \Omega \times (0,T), \label{eq:mixed_w} \\
		M(x,t) + E(x) I w''(x,t) &= 0, &&(x,t) \in \Omega \times (0,T) \label{eq:mixed_M}
	\end{align}
\end{subequations}
with the initial conditions $w(x,0)=\dot w(x,0)=0$, $x\in\Omega$.

Let $\Gamma_w,\Gamma_M$ denote the sets of end points at which $w$ and $M$, respectively, are prescribed (as zero) due to the boundary conditions: $\Gamma_w=\Gamma_M=\{0,L\}$ for the simply supported beam. We define
\begin{align}
		\label{eq:spaces}
	\begin{split}
	V_w &\coloneqq \{\, v\in H^1(\Omega) \colon v = 0 \text{ on } \Gamma_w \,\}, \\
	V_M &\coloneqq \{\, q\in H^1(\Omega) \colon q = 0 \text{ on } \Gamma_M \,\}.
	\end{split}
\end{align}
Then the weak form of \eqref{eq:mixed_strong} seeks $(w,M)$ with $(w(\cdot,t),M(\cdot,t))\in V_w\times V_M$ such that
\begin{align}
\begin{split}
	&\int_\Omega \rho A_r\,\ddot{w}\,v\,\dd x
	+ \int_\Omega M'\,v'\,\dd x
	+ \int_\Omega M\,q\,\dd x \\
	&\quad - \int_\Omega EI\,w'\,q'\,\dd x
	- \int_\Omega E'I\,w'\,q\,\dd x
	= \int_\Omega f\,v\,\dd x
\end{split}
	\label{eq:weak}
\end{align}
holds for all test functions $(v,q)\in V_w\times V_M$ and all $t\in(0,T)$.
Since the last two integrals on the left-hand side are the only terms that contain $E$, we abbreviate them as
\begin{align}
  b(E;w,q) \coloneqq -\int_\Omega E\,I\,w'\,q'\,\dd x-\int_\Omega E'\,I\,w'\,q\,\dd x.
  \label{eq:bform}
\end{align}
 The form $b$ is linear in $E$ and is the weak form of $\int_\Omega E\,I\,w''\,q\,\dd x$. Only first derivatives of $w$ and $M$ appear after integration by parts, so both fields are sought in $H^1(\Omega)$. In addition, the displacement $w$ must be $H^2$ between the jumps of $E$ for a discontinuous $E$ (see below).
Since the essential (Dirichlet) boundary values of $w$ and $M$ are zero, trial and test spaces coincide.
Because $E\in BV(\Omega)$, the derivative $E'$ in \eqref{eq:weak} is a finite measure.
The boundary terms of \eqref{eq:weak}, $-\bigl[M'v\bigr]_0^L$ and $+\bigl[EI\,w'\,q\bigr]_0^L$, vanish since $v=q=0$ at $x=0$ and $x=L$.

For a piecewise-constant $E$ as in \eqref{eq:param}, $E'$ is a sum of Dirac measures at the finitely many points where $E$ jumps. Let $\bar x\in\Omega$ denote such a jump point, and let $\bar x^+$ and $\bar x^-$ indicate the one-sided limits from the right and from the left, respectively, e.g., $E(\bar x^\pm)=\lim_{s\to 0^+}E(\bar x\pm s)$. For a function $g$, we write $\llbracket g\rrbracket=g(\bar x^+)-g(\bar x^-)$ for its jump and $\{\!\{g\}\!\}=\tfrac12\bigl(g(\bar x^+)+g(\bar x^-)\bigr)$ for its average at $\bar x$. The last integral in \eqref{eq:bform} then becomes $-\sum_{\bar x}I\,\llbracket E\rrbracket\,\{\!\{w'\}\!\}\,q$, evaluated at the jump points; we call these point terms the jump terms. The one-sided slopes $w'(\bar x^\pm)$ in $\{\!\{w'\}\!\}$ exist because $w \in H^2(\Omega)$ on each interval between the jumps of $E$.\footnote{A function in $H^1(\Omega)$ is continuous in $\Omega$, but its derivative is only in $L^2(\Omega)$ and can take any value in a null set, whereas $w\in H^2(\Omega)$ on an interval gives $w'\in H^1(\Omega)$ and hence a continuous derivative there.} The jump terms make the weak form enforce a continuous slope: Integrating $b$ by parts on each interval leaves the term $I\bigl(\llbracket E\,w'\rrbracket-\llbracket E\rrbracket\{\!\{w'\}\!\}\bigr)q=I\{\!\{E\}\!\}\llbracket w'\rrbracket\,q$ at $\bar x$, so $\llbracket w'\rrbracket=0$, as for the exact solution $w\in H^2(\Omega)$. Without them, the weak form would enforce the continuity of $EI\,w'$ instead of $w'$ at $\bar x$, i.e., it would describe a different problem (see \cref{sec:results} for the effect on the computed deflection).

\subsection{Measurements and parameter identification}
\label{subsec:measurement}
\label{subsec:inverse}

We consider measurements of the beam's transverse displacement in $\Omega\times(0,T)$, modeled as
\begin{align}
	z(x,t) = w(x,t; E_\text{true}) + \eta(x,t),\quad (x,t)\in \Omega\times(0,T),
	\label{eq:obs_model}
\end{align}
where $w(x,t;E)$ denotes the solution of \eqref{eq:mixed_strong} for a modulus $E$, $E_\text{true}$ is the true modulus and $\eta(x,t)$ is zero-mean Gaussian measurement noise with constant variance $\sigma^2$ and uncorrelated in space and time. In the numerical experiments, $E_\text{true}$ is prescribed to generate synthetic data; only $z$ is provided to the optimization, not $E_\text{true}$.

Although the measured displacement $z$ is available in the whole domain, the inverse problem is formulated with a sensor density field $\chifield\colon\Omega\to[0,1]$ that weights how much each spatial location contributes to the data misfit, i.e., to the squared difference $(w-z)^2$ between the computed and the measured displacement, integrated over $\Omega\times(0,T)$. A value $\chifield(x) \approx 1$ corresponds to a sensor at $x$, whereas $\chifield(x) \approx 0$ represents no sensor. The sensor density is constrained to the admissible set
\begin{align}
	\mathcal{U}_\text{ad} \coloneqq \left\{\chifield \in L^\infty(\Omega) \colon
	0 \le \chifield \le 1 \text{ a.e.},\,
	\int_\Omega \chifield \, \dd x = L_\text{budget}
	\right\},
	\label{eq:admissible}
\end{align}
where $L^\infty(\Omega)$ denotes the space of essentially bounded functions in $\Omega$, and $L_\text{budget}>0$ denotes the total available sensor budget, which is required to be allocated in full.

Since intermediate densities $0<\chifield(x)<1$, $x\in\Omega$, have no meaning as a sensor placement, we follow the Solid Isotropic Material with Penalization (SIMP) approach of structural topology optimization (see \cite{Bendsoe1989}): The density enters the physics only through
\begin{align}
  \chifield_\text{phys}(x) \coloneqq \chifield(x)^{r},\quad x\in\Omega, \quad r\ge1 .
  \label{eq:simp}
\end{align}
For $r>1$, an intermediate density contributes less than proportionally to the data misfit, which favors concentrating the budget at fewer locations, where $\chifield$ takes values of or close to $1$. The penalized density $\chifield_\text{phys}$ is used wherever the density weights the physics, whereas the budget constraint in \eqref{eq:admissible} acts on $\chifield$ itself.

The admissible set of the modulus is
\begin{align*}
\mathcal{P}\coloneqq\{E\in BV(\Omega)\colon E \text{ is of the form \eqref{eq:param}},\ E_\text{min}\le E\le E_\text{max}\ \text{a.e.}\}.
\end{align*}

Given a fixed sensor density $\chifield\in\mathcal U_\text{ad}$, and measured data $z\in L^2(\Omega)$ for all $t \in (0,T)$, the inner problem recovers the spatially varying modulus by solving the optimization problem
\begin{align}
  E^*(\chifield)\coloneqq\argmin_{E\in\mathcal{P}}\;J(E;\chifield)
  \label{eq:inner_obj}
\end{align}
with
\begin{align}
J(E;\chifield)\coloneqq\frac{1}{2}\int_0^T \!\! \int_\Omega \chifield_\text{phys}\left(w(x,t;E) - z(x,t)\right)^2 \,\dd x\,\dd t+\mathcal R(E),
\label{eq:inner_J}
\end{align}
where $\mathcal R$ is a regularization term, specified in \eqref{eq:reg} below, and the semicolon separates the optimization variable $E$ from the fixed density $\chifield$.
In general, the identification of a coefficient of a PDE from noisy data is ill-posed and needs to be regularized \cite{EnglHankeNeubauer1996,KaltenbacherNeubauerScherzer2008}. Since damage is local and reduces the stiffness but never increases it, we take $E_\text{max}=E_\text{ref}$, i.e., $p\le1$ with $p=E/E_\text{ref}$ from \eqref{eq:param} (the inner solver treats this bound as a box constraint $p_k\le1$ on every parameter, cf.\ \cref{subsec:inner_algo}) and regularize the deviation from the healthy state $p=1$ with
\begin{align}
  \mathcal R(E)\coloneqq\alpha\int_\Omega\left(1-\frac{E}{E_\text{ref}}\right)\,\dd x,
  \label{eq:reg}
\end{align}
where $\alpha>0$ is the regularization parameter. Since $E\le E_\text{ref}$ on $\mathcal P$, the integrand in \eqref{eq:reg} is nonnegative, so that $\mathcal R(E)=\alpha\norm{1-E/E_\text{ref}}_{L^1(\Omega)}$ is the scaled $L^1$ norm of the deviation from the healthy state; for $E_\text{max}>E_\text{ref}$, $\mathcal R$ would decrease for stiffer moduli and thus reward a stiffening. As an $L^1$ norm, it favors moduli that equal $E_\text{ref}$ exactly on most of the beam: A healthy element stays at $p=1$ unless the derivative of the data misfit with respect to $p_k$ exceeds $\alpha|\Omega_k|$ (where $|\Omega_k|$ denotes the length of $\Omega_k$, cf.\ \cref{subsec:beam}). A common alternative is the quadratic term $\frac\alpha2\int_\Omega(1-p)^2\,\dd x$; the interested reader can find a comparison of the two terms in \cref{app:comparison_regularization}.

\subsection{Optimal sensor placement as a bilevel problem}
\label{subsec:bilevel}

This subsection defines the outer problem, which seeks a sensor density $\chifield\in\mathcal U_\text{ad}$ whose measurements determine the parameters $\bm{p}$ of \eqref{eq:param} as precisely as possible for a given sensor budget. We first use the FIM to quantify the information that the measurements carry about $\bm{p}$, then reduce the FIM to a scalar design criterion, and finally couple this criterion with the inner problem \eqref{eq:inner_obj}, which yields the bilevel problem \eqref{eq:bilevel_full}.

For $k=1,\dots,N_p$, let $s_w^{(k)}\coloneqq\partial w/\partial p_k$ denote the sensitivity of the solution $w(x,t;E(\bm{p}))$ of \eqref{eq:mixed_strong} with respect to the parameter $p_k$, i.e., the change of the displacement caused by a change of the modulus in $\Omega_k$. We collect them in the vector $\bm{s} \coloneqq \left(s_w^{(1)},\dots,s_w^{(N_p)}\right)^\top$. The sensitivities solve the tangent linear model (TLM), i.e., the linearization of \eqref{eq:mixed_strong} with respect to $E$, which will be derived in \cref{subsec:tlm}, where it is also used to compute the sensitivities. Since $E$ is described by the $N_p$ parameters as in \eqref{eq:param}, the Fisher information of a sensor density $\chifield$ is the $N_p\times N_p$ matrix $\bm{F}$ with the entries
\begin{align}
  F_{jk}(\chifield,E)\coloneqq\int_0^T\!\!\int_\Omega\chifield_\text{phys}\,s_w^{(j)}\,s_w^{(k)}\,\dd x\,\dd t,\qquad j,k=1,\dots,N_p,
  \label{eq:fim_cont}
\end{align}
where the sensitivities are evaluated at $E$, and $\chifield_\text{phys}$ is the measurement density \eqref{eq:simp}: The data at $x$ carry noise of variance $\sigma^2/\chifield_\text{phys}(x)$ so that the misfit term of $J$ in \eqref{eq:inner_J} is, up to the factor $\sigma^{-2}$, the negative log-likelihood of the data, and $\bm{F}$ is the Fisher information matrix of this likelihood. The FIM quantifies the information that the measurements \eqref{eq:obs_model} carry about $\bm{p}$: Let $\widehat{\bm{p}}$ denote an unbiased estimator of $\bm{p}$ computed from these measurements. Under the Gaussian noise model of \eqref{eq:obs_model} with the measurement density $\chifield_\text{phys}$ and a local linearization of the map $\bm{p}\mapsto w$, the Cramér--Rao bound \cite{Rao1945,Cramer1946} gives $\operatorname{Cov}(\widehat{\bm{p}}) \succeq \sigma^2 \bm{F}^{-1}$, where $\operatorname{Cov}(\widehat{\bm{p}})=\mathbb E\bigl[(\widehat{\bm{p}}-\bm{p})(\widehat{\bm{p}}-\bm{p})^\top\bigr]$ is the covariance matrix of $\widehat{\bm{p}}$ and $\bm{X}\succeq \bm{Y}$ means that $\bm{X}-\bm{Y}$ is positive semidefinite for all symmetric matrices $\bm{X},\bm{Y}\in\mathbb R^{N_p\times N_p}$. Thus, a small $\bm{F}^{-1}$ means a small lower bound on the covariance of the estimated parameters. Here, $\bm{F}$ is symmetric positive semidefinite; it is singular if the sensitivities are linearly dependent and ill-conditioned if they are nearly so. We therefore define the regularized FIM by
\begin{align}
  \bm{F}_\varepsilon(\chifield,E)\coloneqq \bm{F}(\chifield,E)+\varepsilon \bm{I}_d,
  \label{eq:fim_reg}
\end{align}
where $\bm{I}_d$ denotes the $N_p\times N_p$ identity matrix and $\varepsilon>0$, so that $\bm{F}_\varepsilon$ is symmetric positive definite for every $\chifield$ and $E$. The parameter $\varepsilon$ is a numerical regularization of $\bm{F}$: It keeps $\bm{F}_\varepsilon$ regular for nearly singular layouts, and $\varepsilon$ must be small compared with the smallest eigenvalue $\lambda_\text{min}$ of $\bm{F}$ for the layouts that compete for the optimum, so that it does not change which layout is best; its value is given in \cref{subsec:setup}.\footnote{In a Bayesian reading, $\bm{F}_\varepsilon/\sigma^2$ is the posterior precision of $\bm{p}$ for the linearized model and a weak Gaussian prior with covariance $(\sigma^2/\varepsilon)\bm{I}_d$, and $\sigma^2\tr(\bm{F}_\varepsilon^{-1})$ is the trace of the posterior covariance.}

Among the scalar criteria of optimal experimental design \cite{Fedorov1972,AtkinsonDonev1992}, we use the A-optimality criterion, i.e., the trace of the inverse FIM. The objective of the outer problem, called the outer objective in the following, is this criterion,
\begin{align}
  \Phi(\chifield,E)\coloneqq\tr\bigl(\bm{F}_\varepsilon(\chifield,E)^{-1}\bigr).
  \label{eq:a_opt}
\end{align}
By the Cramér--Rao bound, $\sigma^2\tr(\bm{F}^{-1})$ is a lower bound on the sum of the variances of the estimated parameters. A small $\Phi$ therefore means that, on average, each parameter can be estimated with low uncertainty by the sensor layout $\chifield$.

The FIM, and hence $\Phi$, depends on the modulus through the sensitivities. Since the true modulus is unknown to the optimizer, $\Phi$ is evaluated at the modulus $E^*(\chifield)$ that the inner problem \eqref{eq:inner_obj} identifies from the measurements of the layout $\chifield$. Combining the above, the complete bilevel problem reads
\begin{align}
  \min_{\chifield \in \mathcal{U}_\text{ad}} \;
  \Phi(\chifield, E^*(\chifield))
  \quad\text{s.t.}\quad
  E^*(\chifield) = \argmin_{E \in \mathcal{P}} J(E;\, \chifield).
  \label{eq:bilevel_full}
\end{align}
This coupling, in which the outer objective depends on the optimal solution of the inner problem, is an instance of a bilevel optimization problem, see, e.g., \cite{Dempe2020}. Eliminating the inner problem gives the reduced outer objective $\widehat\Phi(\chifield)\coloneqq\Phi(\chifield,E^*(\chifield))$, which depends on $\chifield$ alone: It is the criterion of the layout $\chifield$ at the modulus identified from the data of this layout. A change of $\chifield$ therefore also changes $E^*(\chifield)$. The derivative $\nabla\widehat\Phi$, which the optimizer of \eqref{eq:bilevel_full} needs, contains this change, whereas the partial derivative of $\Phi(\chifield,E)$ at fixed $E$ does not (\cref{subsec:gradient_decomp}).
The data $z$ contain one realization of the noise; therefore $\widehat\Phi$ and, in general, the optimal layout depend on it.

For $r=1$ in \eqref{eq:simp} and fixed $E$, the FIM \eqref{eq:fim_cont} is linear in $\chifield$, so $\chifield\mapsto \bm{F}_\varepsilon(\chifield,E)$ is affine; since $\bm{X}\mapsto\tr(\bm{X}^{-1})$ is convex for symmetric positive definite matrices \cite{Boyd2004}, $\Phi(\cdot,E)$ is convex and weak-$*$ continuous, and since $\mathcal U_\text{ad}$ is convex and weak-$*$ compact in $L^\infty(\Omega)$, a minimizer exists, i.e., the outer problem is well-posed for fixed $E$. For $r>1$ this argument fails, because $\chifield\mapsto\chifield^r$ is not weak-$*$ continuous, and we do not claim existence in $L^\infty(\Omega)$. We use $r>1$ only for the discretized density (\cref{subsec:setup}), where the admissible set is compact and a minimizer exists for fixed $E$, to penalize intermediate densities (\cref{subsec:simp}).

\section{Optimization approach}
\label{sec:optim_approach}

\begin{figure}[tbp]
  \centering
  \includegraphics{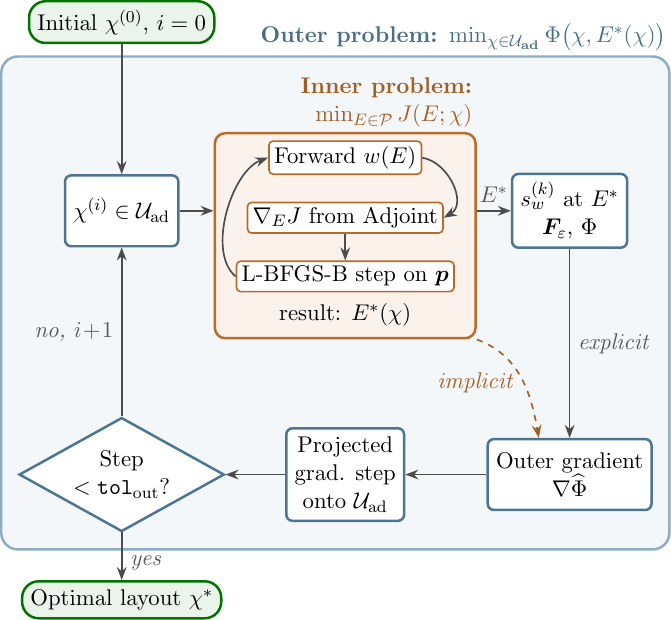}%
  \caption{Outer-inner loop of the bilevel optimization problem~\eqref{eq:bilevel_full}. In outer iteration $i$, the inner problem identifies the modulus $E^*(\chifield^{(i)})$ for the current density $\chifield^{(i)}$ with L-BFGS-B steps, each with a forward and an adjoint solve. The sensitivities $s_w^{(k)}$ at $E^*$ give the regularized FIM $\bm{F}_\varepsilon$ and the optimality criterion $\Phi$. The gradient $\nabla\widehat\Phi$ of the reduced outer objective has an explicit part and an implicit part through $E^*(\chifield)$ (dashed); a projected gradient step gives $\chifield^{(i+1)}$, until the step is shorter than $\texttt{tol}_\text{out}$ (as defined in \cref{subsec:outer_algo}).}
  \label{fig:bilevel_loop}
\end{figure}

This section introduces the optimization approach that is used to solve the bilevel optimization problem \eqref{eq:bilevel_full}.
Both levels of \eqref{eq:bilevel_full} are solved with gradient-based methods. The outer problem is solved with a projected gradient method for the reduced outer objective $\widehat\Phi$, whose derivative is obtained with the implicit function theorem (IFT) applied to the optimality conditions of the inner problem. The resulting loop is sketched in \cref{fig:bilevel_loop}: For the current density $\chifield^{(i)}$, where $i$ denotes the iteration number of the outer problem of the outer problem, the inner problem identifies $E^*\bigl(\chifield^{(i)}\bigr)$ with the L-BFGS-B method (which will be described further in \cref{subsec:inner_algo}), the sensitivities $s_w^{(k)}$ at $E^*\bigl(\chifield^{(i)}\bigr)$ define the FIM and $\Phi$, and a projected gradient step with the gradient $\nabla\widehat\Phi$, which can be decomposed into an explicit and implicit part, updates $\chifield$ until convergence.

All derivatives are obtained from continuous Lagrangians with the fundamental lemma of the calculus of variations \cite{Lions1971,HinzeEtAl2009}. The equations are solved numerically using the finite element method. For the discretization of the domain, the same finite elements and Newmark-$\beta$ scheme as the forward problem is used, such that each discrete adjoint problem is the exact adjoint of the corresponding discrete forward problem (verified with a dot-product test\footnote{\label{fn:dot}The dot-product test checks that a discrete adjoint solver is the exact transpose of the discrete forward solver. Let $\mathcal N$ map the right-hand sides of the forward problem at all time steps to its solution, and $\mathcal B$ those of the adjoint problem to its solution. Then $\langle\bm b,\mathcal N\bm a\rangle=\langle\mathcal B\bm b,\bm a\rangle$ holds for all vectors $\bm a$, $\bm b$ exactly if $\mathcal B=\mathcal N^\top$; the test evaluates both sides for random $\bm a$, $\bm b$.} in \cref{subsec:verification}); the computed gradients are therefore the exact gradients of the discrete objectives. Since this section focuses on the optimization from a continuous perspective, we postpone a more detailed description of the discretization to \cref{subsec:setup}. \Cref{sec:adjoint} derives the gradients of both levels: \Cref{subsec:gradient_decomp} splits $\nabla\widehat\Phi$ into its explicit and implicit part, and \cref{subsec:first_order_adjoint,subsec:tlm,subsec:second_order_adjoint,subsec:exact_hessian,subsec:outer_gradient} derive the required derivatives. \Cref{sec:optimization} describes the inner and outer algorithms.

\subsection{Adjoint-based gradient computation}
\label{sec:adjoint}

In this subsection, the state is the solution $\left( w(x,t;E), M(x,t;E) \right)$ of \eqref{eq:mixed_strong} for the modulus $E$, and derivatives with respect to $E$ or $\bm{p}$, such as the sensitivities, are total derivatives through this dependence on $E$. In the Lagrangians below, in contrast, the states, the adjoints and $E$ are independent variables, and the adjoint equations are the stationarity conditions with respect to the state.

\subsubsection{Gradient decomposition: explicit and implicit parts}
\label{subsec:gradient_decomp}

Recall the reduced outer objective $\widehat\Phi(\chifield)=\Phi\bigl(\chifield,E^*(\chifield)\bigr)$ of \cref{subsec:bilevel}, where $\Phi$ is given by \eqref{eq:a_opt} with its sensitivities evaluated at $E^*(\chifield)$. Since $E$ is determined by $\bm{p}$ through \eqref{eq:param}, we use both: derivatives with respect to $E$ in a direction $\delta E$, and partial derivatives with respect to $p_k$, which are the derivatives in the direction $\partial E/\partial p_k=E_\text{ref}\mathbbm 1_{\Omega_k}$. With the parameters $\bm{p}^*$ that correspond to $E^*(\chifield)$, the derivative of $\widehat\Phi$ decomposes as
\begin{align}
  \frac{\dd\widehat\Phi}{\dd\chifield}
  = \underbrace{\left.\frac{\partial\Phi}{\partial\chifield}\right|_{E = E^*}}_{\text{explicit part}}
  + \underbrace{\left.\frac{\partial\Phi}{\partial \bm{p}}\right|_{E = E^*}
    \frac{\dd \bm{p}^*}{\dd\chifield}}_{\text{implicit part}}.
  \label{eq:grad_decomp}
\end{align}
The explicit part keeps $E^*$ and hence the sensitivities $s_w^{(k)}$ fixed and differentiates only the weight $\chifield_\text{phys}$ in \eqref{eq:fim_cont}. The implicit part accounts for the shift of $E^*(\chifield)$, which changes the forward state, the sensitivities and therefore the FIM. It requires $\partial\Phi/\partial\bm{p}$, obtained with a second-order adjoint, and $\dd\bm{p}^*/\dd\chifield$, obtained from the IFT, whose calculations will be described in \cref{subsec:second_order_adjoint} and \cref{subsec:outer_gradient}, respectively. Since $\chifield$ enters the physics only through $\chifield_\text{phys}$, the FIM term of the explicit part and the implicit part both contain the factor $\dd\chifield_\text{phys}/\dd\chifield=r\chifield^{r-1}$.

\subsubsection{First-order continuous adjoint for the inner problem}
\label{subsec:first_order_adjoint}

The gradient of the inner objective \eqref{eq:inner_J} is computed from the Lagrangian
\begin{align}
  \mathcal{L}_1=J+\int_0^T\!\!\int_\Omega\Bigl[\lambda_w\bigl(\rho A_r\,\ddot w-M''-f\bigr)
  +\lambda_M\bigl(M+EI\,w''\bigr)\Bigr]\dd x\,\dd t
  \label{eq:lagrangian_1st}
\end{align}
with adjoint fields $\lambda_w$, $\lambda_M$ for the state equations \eqref{eq:mixed_strong}. 
Stationarity of $\mathcal{L}_1$ with respect to $w$ and $M$ yields the \emph{first-order adjoint system}
\begin{subequations}
\label{eq:adjoint_1st}
	\begin{align}
\rho A_r\,\ddot{\lambda}_w(x,t) + \bigl(E I\,\lambda_M\bigr)''(x,t) &= -\chifield_\text{phys}(x)\,(w-z)(x,t),\, (x,t)\in\Omega\times(0,T), \label{eq:adj1_w} \\
\lambda_M(x,t) - \lambda_w''(x,t) &=0,\, (x,t)\in\Omega\times(0,T), \label{eq:adj1_M}
\end{align}
\end{subequations}
with the final conditions $\lambda_w(x,T)=\dot\lambda_w(x,T)=0$, $x\in\Omega$, and the same homogeneous boundary conditions as for $(w,M)$. The interested reader is referred to \cref{app:first_order_adjoint} for its derivation. It has the operator structure of the forward system and is solved backward in time with the same discretization. Differentiating $\mathcal{L}_1$ with respect to $E$ in a direction $\delta E$ and integrating by parts once in $x$ gives, with $b$ as defined in \eqref{eq:bform},
\begin{align}
  \dd J[\delta E]=\int_0^T b(\delta E;w,\lambda_M)\,\dd t+\mathcal R'(E)[\delta E],
  \quad \frac{\partial J}{\partial p_k}=\dd J\bigl[E_\text{ref}\mathbbm{1}_{\Omega_k}\bigr].
  \label{eq:inner_grad}
\end{align}
The derivative in a general direction $\delta E$ is valid for any parametrization; the derivative with respect to $p_k$ follows with $\delta E=E_\text{ref}\mathbbm 1_{\Omega_k}$, and the derivative of $\mathcal R$ in this direction is $-\alpha|\Omega_k|$, with the length $|\Omega_k|$ of $\Omega_k$. Since $b$ contains $(\delta E)'$, the derivative in the direction $\mathbbm{1}_{\Omega_k}$ also contains the point contributions $I\,\{\!\{w'\}\!\}\,\lambda_M$ at the two ends of $\Omega_k$, i.e., the derivatives of the jump terms. A single backward solve provides the gradient for all $N_p$ parameters, whereas central finite differences require $2N_p$ forward solves \cite{Giles2000}.
For a piecewise-constant $E$, the product $EI\,\lambda_M$ is continuous, whereas $\lambda_M$ jumps where $E$ jumps; the point contributions at the ends of $\Omega_k$ are taken with the one-sided values of $\lambda_M$ from within $\Omega_k$.

\subsubsection{Sensitivity analysis: tangent linear model}
\label{subsec:tlm}

The sensitivities in the FIM are Gâteaux derivatives of the state, $s_w[\delta E](x,t)\allowbreak=\allowbreak\lim_{\theta\to0}\bigl(w(x,t;E+\theta\,\delta E)-w(x,t;E)\bigr)/\theta$, and analogously $s_M[\delta E]$; in particular, $s_w^{(k)}=s_w[E_\text{ref}\mathbbm{1}_{\Omega_k}]$ in \eqref{eq:fim_cont}. Taking the total derivative of \eqref{eq:mixed_strong} with respect to $E$ in the direction $\delta E$, with $w=w(x,t;E)$ and $M=M(x,t;E)$, gives the TLM
\begin{subequations}
\label{eq:tlm}
\begin{align}
  \rho A_r\,\ddot s_w(x,t) - s_M''(x,t) &= 0,\quad (x,t)\in\Omega\times(0,T), \\
s_M(x,t) + E(x)I\,s_w''(x,t)&= -I\,w''(x,t)\,\delta E(x),\quad (x,t)\in\Omega\times(0,T),
\end{align}
\end{subequations}
with zero initial conditions and the homogeneous boundary conditions of $(w,M)$. Taking the total derivative of the weak form \eqref{eq:weak} in the direction $\delta E$ gives the TLM in weak form, which seeks $(s_w,s_M)$ with $(s_w(\cdot,t),s_M(\cdot,t))\in V_w\times V_M$ such that
\begin{align}
  \int_\Omega \rho A_r\,\ddot s_w\,v\,\dd x+\int_\Omega s_M'\,v'\,\dd x+\int_\Omega s_M\,q\,\dd x+b(E;s_w,q)=-b(\delta E;w,q)
  \label{eq:tlm_weak}
\end{align}
for all $(v,q)\in V_w\times V_M$ and all $t\in(0,T)$. The operator is that of the forward problem and only the source depends on $\delta E$, so the $N_p$ sensitivities $s_w^{(k)}$ of \eqref{eq:fim_cont} share one factorization of the discrete system (\cref{subsec:setup}); they are verified in \cref{subsec:verification}.

\subsubsection{Second-order adjoint for the implicit gradient}
\label{subsec:second_order_adjoint}

The implicit part of \eqref{eq:grad_decomp} needs the derivative $\partial\Phi/\partial\bm{p}$ of the outer objective with respect to the parameters at fixed $\chifield$. Computed directly, it would need the second derivatives $\partial s_w^{(j)}/\partial p_m$ of the state, i.e., $N_p(N_p+1)/2$ further linear problems. The second-order adjoint derived in this subsection gives it instead from $N_p$ adjoint solves with one factorization; the full derivation can be found in \cref{app:second_order_adjoint}.

At fixed $\chifield$, $\Phi$ depends on $E$ through the sensitivities, which solve \eqref{eq:tlm}. Its gradient $\partial\Phi/\partial\bm{p}$ with respect to the parameters is therefore computed with the adjoint of the TLM, a \emph{second-order adjoint} \cite{WangNavon1992}. With $\delta(\bm{F}_\varepsilon^{-1})=-\bm{F}_\varepsilon^{-1}\,\delta \bm{F}\,\bm{F}_\varepsilon^{-1}$, the cyclic property of the trace gives $\delta\Phi=-\tr(\bm{F}_\varepsilon^{-1}\,\delta \bm{F}\,\bm{F}_\varepsilon^{-1})=-\tr(\bm{F}_\varepsilon^{-2}\,\delta \bm{F})$. With $\delta F_{jk}=\int_0^T\!\int_\Omega\chifield_\text{phys}\bigl(\delta s_w^{(j)}s_w^{(k)}+s_w^{(j)}\delta s_w^{(k)}\bigr)\,\dd x\,\dd t$ and the symmetry of $\bm{F}_\varepsilon$, the variation of $\Phi$ with respect to the sensitivities is
\begin{align}
  \begin{gathered}
  \delta\Phi=-2\int_0^T\!\!\int_\Omega\chifield_\text{phys}\,\bm{s}^\top\bm{F}_\varepsilon^{-2}\,\delta\bm{s}\,\dd x\,\dd t=\int_0^T\!\!\int_\Omega \bm{\xi}^\top\delta\bm{s}\,\dd x\,\dd t,
  \\
  \bm{\xi}(x,t)=-2\,\chifield_\text{phys}(x)\,\bm{F}_\varepsilon^{-2}\bm{s}(x,t),\quad (x,t)\in\Omega\times(0,T),
  \end{gathered}
  \label{eq:soa_source}
\end{align}
with the vector of sensitivities $\bm{s}$ specified in \cref{subsec:bilevel}, the vector $\delta\bm{s}$ of the variations $\delta s_w^{(j)}$ and the components $\xi^{(j)}$ of $\bm{\xi}$. Adjoining the $N_p$ TLMs with multipliers $(\mu_w^{(j)},\allowbreak\mu_M^{(j)})$ gives the Lagrangian
\begin{align}
\begin{split}
  \mathcal{L}_2=\Phi+\sum_{j=1}^{N_p}\int_0^T\!\!\int_\Omega\Bigl[
  &\mu_w^{(j)}\left(\rho A_r\,\ddot s_w^{(j)}-s_M^{(j)\prime\prime}\right)\\
  &+\mu_M^{(j)}\left(s_M^{(j)}+EI\,s_w^{(j)\prime\prime}+E_\text{ref}\,I\,w''\,\mathbbm{1}_{\Omega_j}\right)\Bigr]\dd x\,\dd t .
\end{split}
  \label{eq:lagrangian_2nd}
\end{align}
Stationarity with respect to $s_w^{(j)}$ and $s_M^{(j)}$ yields, for $j=1,\dots,N_p$,
\begin{subequations}
\label{eq:soa_system}
\begin{align}
\rho A_r\,\ddot\mu_w^{(j)}(x,t)+\bigl(EI\,\mu_M^{(j)}\bigr)''(x,t)&= -\xi^{(j)}(x,t),\quad (x,t)\in\Omega\times(0,T),\\
\mu_M^{(j)}(x,t)-\mu_w^{(j)\prime\prime}(x,t)&= 0,\quad (x,t)\in\Omega\times(0,T),
\end{align}
\end{subequations}
with $\mu_w^{(j)}(x,T)=\dot\mu_w^{(j)}(x,T)=0$, $x\in\Omega$, and the homogeneous boundary conditions of $(w,M)$, i.e., the first-order adjoint system \eqref{eq:adjoint_1st} with $\xi^{(j)}$ in place of $\chifield_\text{phys}(w-z)$. The parameter $p_m$, $m\in\{1,\dots,N_p\},$ enters $\mathcal{L}_2$ through the coefficient $E I$ of every TLM and, since $\partial w/\partial p_m=s_w^{(m)}$, through the source of every TLM. Differentiating $\mathcal{L}_2$ with respect to $p_m$ and integrating by parts once in $x$, as for \eqref{eq:inner_grad}, gives
\begin{align}
  \frac{\partial \Phi}{\partial p_m}
  = \sum_{j=1}^{N_p}\int_0^T\underbrace{b\bigl(E_\text{ref}\mathbbm{1}_{\Omega_m};\,s_w^{(j)},\mu_M^{(j)}\bigr)}_{\text{\normalsize Term 1: coefficient}}
    +\underbrace{b\bigl(E_\text{ref}\mathbbm{1}_{\Omega_j};\,s_w^{(m)},\mu_M^{(j)}\bigr)}_{\text{\normalsize Term 2: source}}\dd t .
  \label{eq:implicit_grad}
\end{align}
The source $\xi^{(j)}$ contains the $j$-th row of $\bm{F}_\varepsilon^{-2}$ and hence differs for every $j$, so $N_p$ adjoint problems must be solved; they share the transposed operator and thus one factorization; \eqref{eq:implicit_grad} is verified in \cref{subsec:verification}.

\subsubsection{Exact inner Hessian}
\label{subsec:exact_hessian}

The implicit part (\cref{subsec:outer_gradient}) needs the Hessian $\bm{H}=\partial^2J/\partial\bm{p}^2$ of \eqref{eq:inner_J} at $\bm{p}^*$, i.e., the $N_p\times N_p$ matrix with the entries $H_{jk}=\partial^2J/\left(\partial p_j\partial p_k\right)$, $j,k=1,\dots,N_p$. Differentiating \eqref{eq:inner_J} twice gives 
\begin{align}
  H_{jk}=F_{jk}+\mathcal R''_{jk}+\int_0^T\!\!\int_\Omega\chifield_\text{phys}\,(w-z)\,\frac{\partial^2w}{\partial p_j\partial p_k}\,\dd x\,\dd t ,
  \label{eq:hessian_split}
\end{align}
where $F_{jk}$ are the entries of the FIM $\bm{F}$ in \eqref{eq:fim_cont} and $\mathcal R''_{jk}=\partial^2\mathcal R/\partial p_j\partial p_k$ those of the Hessian of the regularization $\mathcal{R}$. One directly obtains $\mathcal R''=0$ since $\mathcal R$ is linear in $\bm{p}$.
The Gauss--Newton approximation $\bm{H}^\text{GN}=\bm{F}+\mathcal R''$ drops the last term of \eqref{eq:hessian_split}. This term vanishes for $w=z$.
For noisy data, $w\neq z$ at $\bm{p}^*$, therefore this term does not vanish; it is small if the model is correct, since the residual $w-z$ at $\bm{p}^*$ then mainly consists of noise. We use the exact Hessian, which costs only one additional adjoint solve; the comparison with the Gauss--Newton Hessian can be found in \cref{subsec:verification}. Its last term would require the second derivatives of $w$, i.e., $N_p(N_p+1)/2$ further linear problems. These are avoided with the first-order adjoint: Since $b$ is linear in $E$, differentiating \eqref{eq:tlm_weak} once more shows that $\partial^2w/\left(\partial p_j\partial p_k\right)$ solves the forward problem with the source $-b(E_\text{ref}\mathbbm{1}_{\Omega_j};s_w^{(k)},q)-b(E_\text{ref}\mathbbm{1}_{\Omega_k};s_w^{(j)},q)$. Testing with the adjoint $(\lambda_w,\lambda_M)$ of \eqref{eq:adjoint_1st} at $\bm{p}^*$ gives
\begin{align}
  \begin{split}
  H_{jk}=F_{jk}+\mathcal R''_{jk}+\int_0^T\Bigl[&b\left(E_\text{ref}\mathbbm{1}_{\Omega_j};\,s_w^{(k)},\lambda_M\right)\\
  &+b\left(E_\text{ref}\mathbbm{1}_{\Omega_k};\,s_w^{(j)},\lambda_M\right)\Bigr]\dd t .
  \end{split}
  \label{eq:exact_hessian}
\end{align}
It only needs the sensitivities, which have already been computed for the FIM, and one first-order adjoint solve at $\bm{p}^*$.
It is verified in \cref{subsec:verification}.

\subsubsection{Gradient of the outer objective}
\label{subsec:outer_gradient}

In this subsection, we derive the gradient of the reduced outer objective with respect to the sensor density, which consists of the two parts of \eqref{eq:grad_decomp}. The outer problem is solved in $L^2(\Omega)$: The projection and the step-size test of \cref{subsec:outer_algo} use its inner product. The gradient $\nabla\widehat\Phi$ therefore is a function in $L^2(\Omega)$ with $\dd\widehat\Phi[\delta\chifield]=\int_\Omega\nabla\widehat\Phi\,\delta\chifield\,\dd x$ for all $\delta\chifield$; the same holds for each of its two parts.

\paragraph{Explicit part.}
Differentiating \eqref{eq:a_opt} at fixed sensitivities gives the explicit part $g_\text{exp}$ of the $L^2(\Omega)$ gradient
\begin{align}
  g_\text{exp}(x)\coloneqq\frac{\delta\Phi}{\delta\chifield}(x)
  =-r\,\chifield(x)^{r-1}\int_0^T\bm{s}(x,t)^\top \bm{F}_\varepsilon^{-2}\,\bm{s}(x,t)\,\dd t,\quad x\in\Omega,
  \label{eq:explicit_grad}
\end{align}
with the vector of sensitivities $\bm{s}$ specified in \cref{subsec:bilevel}.

\paragraph{Implicit part.}
The parameters $\bm{p}^*$ identified by the inner problem \eqref{eq:inner_obj} satisfy $\partial J/\partial p_m(\bm{p}^*;\chifield)=0$, with $J$ from \eqref{eq:inner_J}, for every parameter that is not at a bound. Let $\mathcal{F}$ be the set of these free, i.e., not at a bound, parameters (in practice up to a tolerance, \cref{subsec:setup}). Here, $\mathcal F$ contains mainly the damaged elements, since the healthy ones are held at the bound $p=1$. The implicit part is taken over the free parameters only and assumes that the active set does not change under a perturbation of $\chifield$.
A parameter at an active bound does not move under a small perturbation of $\chifield$. The IFT presumes that the inner solution is locally unique and differentiable with respect to $\chifield$; with the bounds on $\bm{p}$, this also requires a locally constant active set (strict complementarity). Where the active set changes, the reduced objective is not differentiable. With
\begin{align}
  \frac{\partial}{\partial\chifield}\left(\frac{\partial J}{\partial p_k}\right)(x)=r\,\chifield(x)^{r-1}\int_0^T\bigl(w-z\bigr)(x,t)\,s_w^{(k)}(x,t)\,\dd t,\quad x\in\Omega,
  \label{eq:hchip}
\end{align}
the IFT applied to $\partial J/\partial p_k=0$, $k\in\mathcal F$, gives for a perturbation $\delta\chifield$
\begin{align}
  \delta\bm{p}^*_\mathcal{F}=-\bm{H}_{\mathcal F\mathcal F}^{-1}\left(\int_\Omega\frac{\partial}{\partial\chifield}\left(\frac{\partial J}{\partial p_k}\right)\delta\chifield\,\dd x\right)_{k\in\mathcal F},
  \qquad \delta p^*_m=0\quad(m\notin\mathcal F),
  \label{eq:ift}
\end{align}
with $\bm{H}$ from \eqref{eq:exact_hessian}. Equation~\eqref{eq:ift} requires the block $\bm{H}_{\mathcal F\mathcal F}$ of $\bm{H}$ that belongs to the free parameters to be nonsingular. Applying the unconstrained IFT to all parameters, which ignores the bounds, was the dominant error in the bilevel gradient in our tests (which is investigated numerically in \cref{subsec:verification}). Inserting \eqref{eq:ift} into \eqref{eq:grad_decomp} gives the implicit part $g_\text{imp}$ of the gradient, 
\begin{align}
  g_\text{imp}=-\sum_{k\in\mathcal F}\nu_k\,\frac{\partial}{\partial\chifield}\left(\frac{\partial J}{\partial p_k}\right),
  \label{eq:implicit_correction}
\end{align}
where $\bm{\nu}_\mathcal{F}=(\nu_k)_{k\in\mathcal F}$ solves the linear system 
\[
  \bm{H}_{\mathcal F\mathcal F}\,\bm{\nu}_\mathcal{F}=\left(\frac{\partial\Phi}{\partial \bm{p}}\right)_\mathcal{F}
\]
 with $\partial\Phi/\partial p_m$ from \eqref{eq:implicit_grad}; solving for $\bm{\nu}_\mathcal{F}$ avoids forming $\dd\bm{p}^*/\dd\chifield$. With \eqref{eq:explicit_grad} and \eqref{eq:hchip} the $L^2$ gradient $\nabla\widehat\Phi=g_\text{exp}+g_\text{imp}$ of the reduced objective is
\begin{align}
  \nabla\widehat\Phi(x)=r\,\chifield(x)^{r-1}\int_0^T\left[-\bm{s}^\top \bm{F}_\varepsilon^{-2}\bm{s}-(w-z)\sum_{k\in\mathcal F}\nu_k\,s_w^{(k)}\right](x,t)\,\dd t,\quad x\in\Omega.
  \label{eq:outer_grad}
\end{align}
\Cref{eq:outer_grad} is also verified in \cref{subsec:verification}.

\subsection{Optimization algorithms}
\label{sec:optimization}

\subsubsection{Inner problem: regularized parameter identification}
\label{subsec:inner_algo}

The inner problem \eqref{eq:inner_obj} is solved for $\bm{p}$ with the limited-memory BFGS method with box constraints (L-BFGS-B) \cite{ByrdLuNocedalZhu1995}, using the gradient obtained from the adjoint in \eqref{eq:inner_grad} as $\nabla_{\bm{p}}J=(\partial J/\partial p_k)_{k=1}^{N_p}$. The iteration stops only when the largest component of the projected gradient falls below $10^{-12}$, or after 2000 iterations, since the IFT \eqref{eq:ift} requires $\nabla_{\bm{p}}J=0$ on $\mathcal F$; if L-BFGS-B stalls before, it is restarted from the stalled point, at most five times. Every inner solve starts from the healthy state $p=1$, so that $\widehat\Phi$ is a function of $\chifield$ alone and does not depend on the history of previous evaluations.

\subsubsection{Outer problem: projected gradient descent}
\label{subsec:outer_algo}

The outer problem is solved by projected gradient descent in $L^2(\Omega)$,
\begin{align}
  \chifield^{(i+1)}=\Pi\bigl(\chifield^{(i)}-\omega_i\,\nabla\widehat\Phi(\chifield^{(i)})\bigr),
  \label{eq:pgd}
\end{align}
with the iteration index $i$, the step size $\omega_i$ and the $L^2$ projection $\Pi$ onto $\mathcal{U}_\text{ad}$ of \eqref{eq:admissible}. For $y\in L^2(\Omega)$, the optimality conditions of the projection give, pointwise in $\Omega$,
\begin{align}
  \begin{gathered}
  \Pi(y)(x)=\min\bigl\{1,\max\{0,\,y(x)-\tau\}\bigr\},\quad x\in\Omega,\\
  \int_\Omega\min\bigl\{1,\max\{0,\,y-\tau\}\bigr\}\,\dd x=L_\text{budget},
  \end{gathered}
  \label{eq:projection}
\end{align}
where the multiplier $\tau$ of the budget constraint is the root of a continuous, non-increasing function of $\tau$. It is found with Brent's method \cite{Brent1973} in the interval $[\min(y)-1,\ \max (y)]$, which contains the root, since the integral in \eqref{eq:projection} equals $|\Omega|\ge L_\text{budget}$ at its left end and $0$ at its right end.
In every iteration the step size starts from the prescribed value $\omega_0$ and is halved until the sufficient-decrease condition
\begin{align}
  \widehat\Phi\bigl(\chifield^{(i+1)}\bigr)\le\widehat\Phi\bigl(\chifield^{(i)}\bigr)
  -\frac{c}{\omega_i}\,\left\|\chifield^{(i+1)}-\chifield^{(i)}\right\|_{L^2(\Omega)}^2,
  \quad c=10^{-4}
  \label{eq:armijo}
\end{align}
holds. If 20 halvings do not give sufficient decrease, $\chifield$ is kept and the current SIMP phase ends (\cref{subsec:simp}); an ascent step is never accepted. Each trial point requires a full inner solve. The iteration stops when $\|\chifield^{(i+1)}-\chifield^{(i)}\|_{L^2(\Omega)}<\texttt{tol}_\text{out}$.

\subsubsection{Physical constraints on the sensor layout}
\label{subsec:physical_constraints}

On a real structure, sensors cannot be placed everywhere: Parts may be inaccessible or occupied by joints, cables or other equipment. Such a no-sensor zone $Z\subset\Omega$, a finite union of intervals and called ``zone'' in the following, restricts the admissible set to
\begin{align}
  \mathcal U_{\text{ad},Z}=\bigl\{\chifield\in\mathcal U_\text{ad}\colon\chifield=0 \text{ a.e.\ in } Z\bigr\},
  \label{eq:admissible_zone}
\end{align}
which is nonempty if and only if $L_\text{budget}\le|\Omega\setminus Z|$, i.e., we need at least $L_\text{budget}$ possible sensor locations. It is again closed and convex, and its $L^2$ projection is given by \eqref{eq:projection} with the upper bound $1$ replaced by $u=1-\mathbbm{1}_Z$, i.e., $\min\{u,\max\{0,y-\tau\}\}$, with $\tau$ from the same scalar root search. This is the reason for using projected gradient descent: Every iterate and every line-search trial satisfies the bounds, the budget and the zones exactly, so each inner solve is done for a physically admissible layout, and a fixed point of \eqref{eq:pgd} at which $\widehat\Phi$ is differentiable is a Karush--Kuhn--Tucker (KKT) point of the constrained problem. Apart from the admissible set, nothing else changes: On $Z$ the density is zero, so the data there are not used, and the inner problem, the sensitivities, the adjoints and SIMP ($0^r=0$) are unaffected; only the initial density must be projected.

\subsubsection{SIMP continuation strategy}
\label{subsec:simp}

To reduce the risk of poor local minima of the penalized problem, $r$ in \eqref{eq:simp} is increased to the final value $r_\text{max}$ in $n_\text{ph}=\max(3,\lceil r_\text{max}\rceil)$ phases,
\begin{align}
  r^{(\ell)}=1+\frac{\ell-1}{n_\text{ph}-1}\,(r_\text{max}-1),
  \qquad \ell=1,\dots,n_\text{ph},
  \label{eq:simp_schedule}
\end{align}
each warm-started from the density of the previous phase and limited to $\max(5,\lfloor K_\text{max}/n_\text{ph}\rfloor)$ iterations, where $K_\text{max}$ is the maximum total number of outer iterations; a phase also ends when $\|\chifield^{(i+1)}-\chifield^{(i)}\|_{L^2(\Omega)}<\texttt{tol}_\text{out}$ or when the line search fails. Increasing $r$ lowers $\chifield_\text{phys}$ wherever $0<\chifield<1$, so $\widehat\Phi$ typically increases at a phase change. The reference value in \eqref{eq:armijo} is therefore re-evaluated at the start of every phase. \Cref{alg:bilevel} summarizes the method.

\begin{algorithm}[t]
\caption{Bilevel optimal sensor placement}
\label{alg:bilevel}
\begin{algorithmic}[1]
\Require initial density $\chifield^{(0)}$ (projected), $r_\text{max}$, $K_\text{max}$, $\texttt{tol}_\text{out}$
\Ensure optimal sensor density $\chifield^*$
\State $\chifield\leftarrow\chifield^{(0)}$
\For{$\ell = 1,\dots,n_\text{ph}$}
  \State $r\leftarrow r^{(\ell)}$ by \eqref{eq:simp_schedule}; evaluate $\widehat\Phi(\chifield)$
  \For{$i = 1,\dots,\max(5,\lfloor K_\text{max}/n_\text{ph}\rfloor)$}
    \State \textbf{Inner solve:} $\bm{p}^*\leftarrow$ L-BFGS-B on \eqref{eq:inner_obj} with \eqref{eq:inner_grad}; forward and adjoint solve at $\bm{p}^*$
    \State \textbf{Sensitivities:} $N_p$ TLM solves \eqref{eq:tlm_weak}; $\bm{F}$ by \eqref{eq:fim_discrete}
    \State \textbf{Explicit part:} $g_\text{exp}$ from \eqref{eq:explicit_grad}
    \State \textbf{Second-order adjoint:} $N_p$ backward solves of \eqref{eq:soa_system}; $\partial\Phi/\partial\bm{p}$ by~\eqref{eq:implicit_grad}
    \State \textbf{Inner Hessian:} $\bm{H}_{\mathcal F\mathcal F}$ by \eqref{eq:exact_hessian}
    \State \textbf{Implicit part:} $g_\text{imp}$ by \eqref{eq:implicit_correction}
    \State \textbf{Step:} $\chifield_\text{old}\leftarrow\chifield$;\ $\chifield\leftarrow\Pi\bigl(\chifield-\omega\,\nabla\widehat\Phi\bigr)$ with $\omega$ from \eqref{eq:armijo}
    \If{no sufficient decrease after 20 halvings} keep $\chifield_\text{old}$; \textbf{break} (next phase) \EndIf
    \If{$\|\chifield-\chifield_\text{old}\|_{L^2(\Omega)}<\texttt{tol}_\text{out}$} \textbf{break} \EndIf
  \EndFor
\EndFor
\State \Return $\chifield^*\leftarrow\chifield$
\end{algorithmic}
\end{algorithm}

\section{Numerical experiments}
\label{sec:results}

This section describes the numerical setup (\cref{subsec:setup}), verifies the derivatives of \cref{sec:optim_approach} (\cref{subsec:verification}) and presents the results (\cref{subsec:results}).

\subsection{Setup}
\label{subsec:setup}

\paragraph{Test problem and settings.}
All experiments use a simply supported steel beam of length $L=\SI{10}{m}$ with $\rho A_r=\SI{78}{kg/m}$,
$I=\SI{8.33e-6}{m^4}$ and $E_\text{ref}=\SI{210}{GPa}$, loaded by $f(x,t)=f_0\sin\!\left(2\pi f_\text{ex}t\right)$ with
$f_0=\SI{1}{kN/m}$ and $f_\text{ex}=\SI{10}{Hz}$, between the second and the third natural frequency of the damaged
beam (\SIlist{1.87;9.08;18.6}{Hz}). The damaged reference state has $E_\text{true}=0.4\cdot E_\text{ref}=\SI{84}{GPa}$ in \eqref{eq:obs_model} on $x\in[4,6]$\,m and $E_\text{true}=E_\text{ref}$ elsewhere, called the damaged beam in the following. Synthetic data are generated with the same discretization and Gaussian noise with standard deviation $\sigma=0.02\,\mathrm{RMS}(w_h)$, with the noise-free discrete displacement $w_h$, at every displacement degree of freedom and time step. The remaining settings can be found in \cref{tab:settings}. Since the data are generated with the same model and discretization as used in the identification, all results except those on model error (\cref{app:model_error}) show the method without model error; and since the noise is added per degree of freedom and time step, its level in the sense of \cref{subsec:measurement} depends on $h$ and $\Delta t$.

\paragraph{Runs and notation.}
We denote a ``run'' as one solution of the bilevel problem with \cref{alg:bilevel} for one data set $z$, i.e., one realization of the noise (a noise draw). Each draw is generated by the random number generator with a fixed seed, and we refer to it by this seed. All runs use the noise draw with seed 42; where seven data sets are used, they consist of the noise-free data and the draws with seeds 42 and 1--5. The identification error is the relative $L^2$ error of $E^*$ with respect to $E_\text{true}$. Since this error depends on the noise draw, we repeat only the identification, not the whole bilevel optimization, for every final layout with the 20 draws with seeds 1--20, the first five of which are those above, and report the mean, median and range of the error. The comparison of two layouts for damage at 7--\SI{9}{m} in \cref{subsec:results} and the studies in \cref{app:comparison_regularization,app:model_error} use a separate set of 20 noise draws (seeds 401--420), which shares no draw with those above. We also report $\Phi$ at $E_\text{true}$, which does not depend on the draw. We write 1/3/9\,m for the binary layout with sensors at the nodes at 1, 3 and \SI{9}{m}, and 0.81/0.38/0.81 at 1/5/9\,m for a density with these nodal values at these nodes and zero at all other nodes.

\begin{table}[!htb]
\centering
\caption{Numerical settings used in all experiments unless stated otherwise.}
\label{tab:settings}
\footnotesize
\begin{tabular}{@{}lp{0.74\textwidth}@{}}
\toprule
Mesh, spaces & 10 elements of length $h=\SI{1}{m}$; $w,M$ quadratic continuous (CG2); $E$ piecewise constant (DG0) ($N_p=10$); $\chifield$ piecewise linear (CG1) (11 nodal values)\\
Constitutive form & with jump terms\\
Time integration & Newmark \cite{Newmark1959}, $\beta=1/4$, $\gamma=1/2$, $\Delta t=\SI{5}{ms}$, $N_t=200$ ($T=\SI{1}{s}$)\\
Inner problem & regularization $\alpha\int_\Omega(1-p)\,\dd x$, $\alpha=10^{-8}$; bounds $\SI{50}{GPa}\le E\le E_\text{ref}$\\
Inner solver & L-BFGS-B, stop at $\|\mathrm{proj}\,\nabla_{\bm{p}}J\|_{\infty} \le 10^{-12}$ only, at most 2000 iterations, start $p=1$, up to 5 restarts from a stalled point\\
Outer problem & $L_\text{budget}=2$ , $\varepsilon=\varepsilon_0h=\SI{7.2e-12}{m^3\,s}$\\
Outer solver & projected gradient, budget projection by Brent's method ($x_\text{tol}=10^{-14}$), initial step size for backtracking $1/\bigl(\max_\Omega\bigl(\nabla\widehat\Phi\bigr)-\min_\Omega\bigl(\nabla\widehat\Phi\bigr)\bigr)$ with the current gradient $\nabla\widehat\Phi$; SIMP $r=1,2,3$; at most 50 iterations, $\texttt{tol}_\text{out}=10^{-3}$\\
Outer gradient & explicit part + implicit correction on the free parameters (active-set tolerance $10^{-8}$), exact inner Hessian on the free block\\
Software & DOLFINx 0.10, PETSc (sparse direct solver MUMPS), Python 3.12, SciPy 1.16\\
Hardware & Intel Core Ultra 9 185H, one core per run\\
\bottomrule
\end{tabular}
\end{table}
The regularization of the FIM (cf.\ \eqref{eq:fim_reg}) is $\varepsilon=\varepsilon_0h$ with $\varepsilon_0=7.2\cdot10^{-12}\,\mathrm{m^2\,s}$ ($\bm{F}$ has the unit $\mathrm{m^3\,s}$), since the eigenvalues resolved by the mesh scale with $h$. For the best binary two-sensor layouts, $\lambda_\text{min}$ of $\bm{F}$ is $2.2\cdot10^{-10}\,\mathrm{m^3\,s}$ (damage at 4--\SI{6}{m}) and $3.1\cdot10^{-10}\,\mathrm{m^3\,s}$ (damage at 7--\SI{9}{m}), i.e., at least 30 times $\varepsilon$.
We chose $\alpha=10^{-8}$ in \eqref{eq:reg}: Among the values from $10^{-11}$ to $10^{-6}$, $\alpha=10^{-8}$ gave the lowest or nearly the lowest misfit for two layouts per damage case.

\paragraph{Discretization.}
Both fields $(w,M)$ of \eqref{eq:weak} and $(\lambda_w, \lambda_M)$ of \eqref{eq:adjoint_1st} are approximated with quadratic $C^0$ Lagrange elements (CG2) in \texttt{DOLFINx} \cite{Baratta2023}. The modulus is piecewise constant (DG0): The intervals $\Omega_k$ of \eqref{eq:param} are the $N_p=10$ elements of length $h$. The density $\chifield$ is piecewise linear (CG1), $\chifield_h=\sum_a\chifield_a\psi_a$, where $a$ describes the node index, with the nodal values $\chifield_a$ and the hat functions $\psi_a$; SIMP is applied to the nodal values, $\chifield_{\text{phys},h}=\sum_a\chifield_a^r\psi_a$. The displacement is $w_h=\sum_a w_a\varphi_a$, where $a$ describes the node index of the CG2 space for $w$, $\varphi_a$ is its nodal basis and $w_a$ the value at the node $x_a$. Time is integrated with the Newmark-$\beta$ scheme; every step solves a linear system with the matrix $\bm{A}$ of the mixed system, i.e., of the bilinear form of \eqref{eq:weak} with the inertia term scaled by $1/(\beta\Delta t^2)$; $\bm{A}$ is not symmetric, and all adjoint problems are solved by the backward recursion with $\bm{A}^\top$, which is the exact adjoint of the forward recursion for every $(\beta,\gamma)$. The adjoint sources are $L^2$ gradients and are therefore assembled as finite element load vectors; the discrete backward sweep is the exact adjoint of the discrete forward problem with this embedding. This is confirmed with the dot-product test in \cref{subsec:verification}. The adjoint $\lambda_M$ of \cref{subsec:first_order_adjoint} is approximated by continuous finite elements, like $M$: It lies in the test space of the moment equation, which is required for the discrete adjoint to be the exact adjoint. Near the jumps of $E$, where $\lambda_M$ jumps, it approximates $\lambda_M$ only in an averaged sense; this does not affect the discrete gradient, which is the exact derivative of the discrete objective (\cref{subsec:verification}), so no convention for the one-sided values is needed there.

With quadratic continuous Lagrange elements on a mesh with nodes at the jumps of $E$, the discrete displacement is $H^2$ on each element, so the jump terms of \cref{subsec:beam} can be evaluated. Their requirement is analyzed numerically in \cref{subsec:verification}.

The sensitivities are expanded like $w_h$, $s_{w,n}^{(k)}=\sum_a\bm{S}_n[a,k]\,\varphi_a$ (CG2 nodes $a$) at the time $t_n=n\Delta t$, with the nodal values $\bm{S}_n[a,k]$ (the subscript $n$ denotes the value at time step $n$); inserting this into \eqref{eq:fim_cont} gives
\begin{align}
  \bm{F}=\sum_{n=1}^{N_t}\Delta t\,\bm{S}_n^\top \bm{W}_\chi\,\bm{S}_n,
  \qquad
  \bm{W}_\chi[a,b]=\int_\Omega\chifield_\text{phys}\,\varphi_a\,\varphi_b\,\dd x,
  \label{eq:fim_discrete}
\end{align}
where $\bm{W}_\chi$ is the finite element mass matrix weighted with $\chifield_\text{phys}$, and the time integral is replaced by the sum over the time steps. In \eqref{eq:exact_hessian}, the last term becomes $\sum_n\Delta t\,(\bm{S}_n^\top \bm{B}_n+\allowbreak \bm{B}_n^\top\bm{S}_n)$ with $\bm{B}_n[a,k]=\allowbreak b(E_\text{ref}\mathbbm{1}_{\Omega_k};\allowbreak\varphi_a,\lambda_{M,n})$, where $\lambda_{M,n}$ is the adjoint $\lambda_M$ at time step $n$; it costs one backward sweep and one assembly per time step.
 A parameter is treated as free if it is farther than $10^{-8}(p_\text{max}-p_\text{min})$ from both bounds $p_\text{min}=E_\text{min}/E_\text{ref}$ and $p_\text{max}=E_\text{max}/E_\text{ref}$. The gradients are taken with respect to the nodal values $\chifield_a$ of $\chifield$, using $\partial\chifield_{\text{phys},h}/\partial\chifield_a=r\chifield_a^{r-1}\psi_a$. The explicit part $g_\text{exp}$ is the derivative of the discrete $\Phi$, and the implicit part is $g_\text{imp}=-\bm{H}_{\chifield p}[:,\mathcal F]\,\bm{\nu}_\mathcal F$ with the discrete counterpart of \eqref{eq:hchip},
\begin{align}
  \bm{H}_{\chifield p}[a,k]=r\,\chifield_a^{r-1}
  \sum_{n=1}^{N_t}\Delta t\int_\Omega \psi_a\,(w_n-z_n)\,s_{w,n}^{(k)}\,\dd x .
  \label{eq:hchip_discrete}
\end{align}
The projection \eqref{eq:projection} becomes the Euclidean projection $\Pi_h$ onto $\{0\le\chifield_a\le u_a,\ \sum_a\chifield_a\,h=L_\text{budget}\}$, i.e., $\Pi_h(y)_a=\min\{u_a,\max\{0,\,y_a-\tau\}\}$, with $u_a=1$ without zones, cf.\ \cref{subsec:physical_constraints}. For the piecewise linear discrete density $\chifield_h$, $\chifield_h=0$ on a zone $Z$ if and only if $\chifield_a=0$ at both nodes of every element $e$ with $|e\cap Z|>0$, since $\chifield_h$ is affine on $e$; the zone is thus imposed exactly by $u_a=0$ at these nodes, which enlarges it to whole elements.

One evaluation of the outer gradient requires (i) the inner solve, with one forward and one first-order adjoint solve per evaluation of $J$ and $\nabla J$, respectively; (ii) $N_p$ tangent linear solves for the sensitivities; (iii) $N_p$ second-order adjoint solves for $\partial\Phi/\partial\bm{p}$; (iv) one adjoint solve and one assembly per time step for the exact Hessian; and (v) one dense $|\mathcal F|\times|\mathcal F|$ linear solve for the IFT. The tangent linear solves share one  factorization of $\bm{A}$, and the adjoint solves one factorization of $\bm{A}^\top$. A central finite-difference approximation of $\partial\Phi/\partial\bm{p}$ would instead require $2N_p$ additional forward solves, each followed by $N_p$ tangent linear solves. About \SI{95}{\percent} of the computation time is spent in the inner solves; the outer gradient, including the sensitivities, only accounts for approximately \SI{5}{\percent} of the computation time.

\subsection{Verification of the derivatives}
\label{subsec:verification}

We verify the discretization and then each derivative of \cref{sec:optim_approach} against central finite differences (FD) of the discrete problem.

\begin{figure}[tbp]
  \centering
  \includegraphics{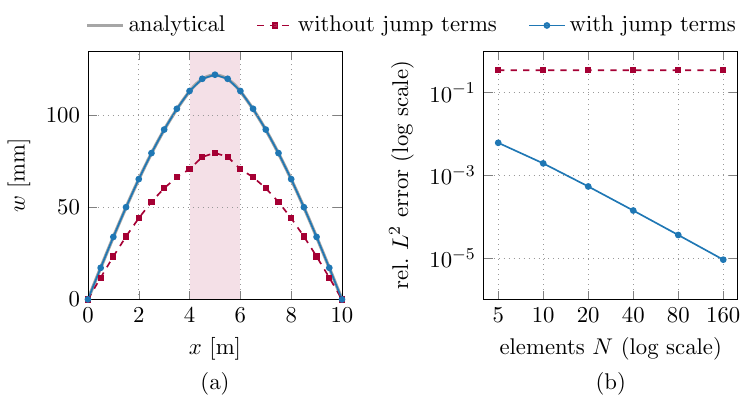}%
  \caption{Static deflection of the damaged beam without and with the jump terms of \cref{subsec:beam}: (a) deflection for 10 elements compared with the analytical deflection, (b) relative $L^2$ error of the deflection versus the number of elements, both axes logarithmic.}
  \label{fig:end_terms}
\end{figure}

\paragraph{Discretization.}
The backward sweep with $\bm{A}^\top$ passes the dot-product test; with a source embedding that does not match the inner product, the test fails. The jump terms are needed: Without them, the static deflection of the damaged beam is \SI{35}{\percent} too small on every mesh, whereas with them it converges at second order (\cref{fig:end_terms}), i.e., the error falls by a factor of about 4 each time the number of elements is doubled.

\begin{figure}[tbp]
  \centering
  \includegraphics{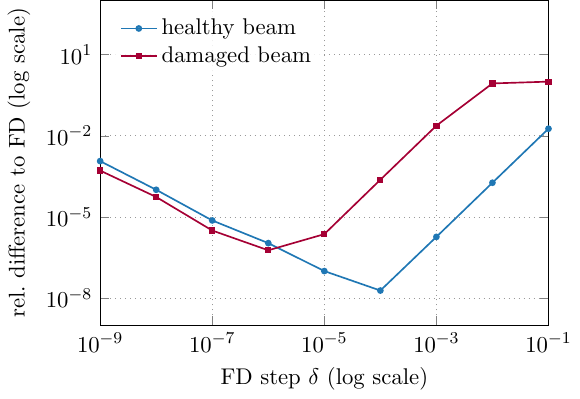}%
  \caption{Inner gradient from the first-order adjoint compared to central finite differences (FD): relative difference versus the FD step, both axes logarithmic.}
  \label{fig:v_inner_adjoint}
\end{figure}

\paragraph{Inner gradient.}
The inner gradient agrees with central finite differences to $1.9\cdot10^{-8}$ (healthy beam) and $5.9\cdot10^{-7}$ (damaged beam) at the best step (cf. \cref{fig:v_inner_adjoint}).

\begin{figure}[tbp]
  \centering
  \includegraphics{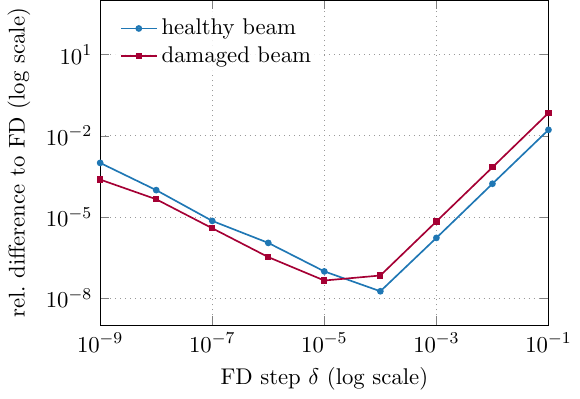}%
  \caption{Sensitivities from the tangent linear model compared to central finite differences (FD): relative difference versus the FD step, both axes logarithmic.}
  \label{fig:v_tlm}
\end{figure}

\paragraph{Sensitivities.}
The sensitivities from the TLM \eqref{eq:tlm_weak} agree with central FD to $1.8\cdot10^{-8}$ (healthy) and $4.5\cdot10^{-8}$ (damaged) (\cref{fig:v_tlm}).

\begin{figure}[tbp]
  \centering
  \includegraphics{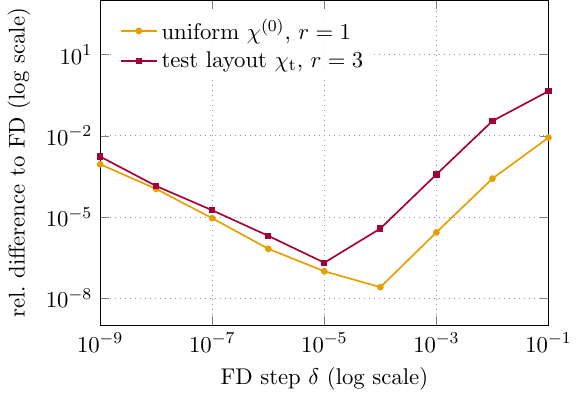}%
  \caption{Gradient $\partial\Phi/\partial \bm{p}$ of the outer objective with respect to the parameters, from the second-order adjoint, compared to central finite differences (FD) for the damaged beam: relative difference versus the FD step, both axes logarithmic.}
  \label{fig:v_soa}
\end{figure}

\paragraph{Second-order adjoint.}
The gradient \eqref{eq:implicit_grad} agrees with central FD to $2.5\cdot10^{-8}$ at the uniform initial density $\chifield^{(0)}$ and $2.0\cdot10^{-7}$ with densities $0.70$/$0.47$/$0.83$ at 1/4/\SI{9}{m} (\cref{fig:v_soa}).

\begin{figure}[tbp]
  \centering
  \includegraphics{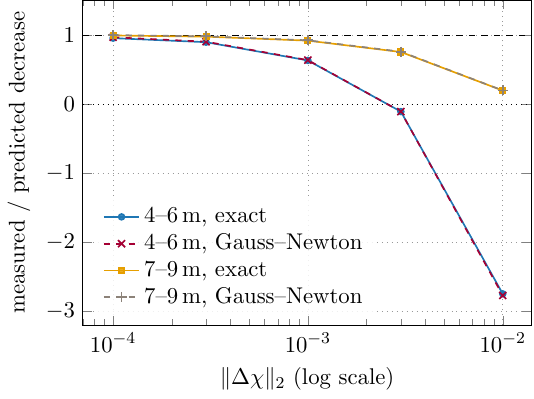}%
  \caption{Ratio of the measured to the predicted decrease of $\widehat\Phi$ along the projected gradient step, with the Gauss--Newton and with the exact inner Hessian, at the iterate of each damage case where the two gradients differ most; step length logarithmic, ratio linear. The curves of the two Hessians coincide.}
  \label{fig:hessian}
\end{figure}

\paragraph{Exact inner Hessian.}
Equation~\eqref{eq:exact_hessian} agrees with central finite differences of the gradient \eqref{eq:inner_grad} to $9.4\cdot10^{-9}$ and $2.9\cdot10^{-8}$ at iterates 1 and 17 of the run for damage at 4--\SI{6}{m} (\cref{subsec:results}) at the best step. In runs with damage at 4--\SI{6}{m} and 7--\SI{9}{m}, the outer gradients obtained with the exact and with the Gauss--Newton Hessian differ by at most $6\cdot10^{-5}$ (relative) and lead to the same line searches, iterations and final layouts; for both, the measured decrease of $\widehat\Phi$ approaches the predicted one for small steps (\cref{fig:hessian}). Since most healthy elements lie at their bound, the free block of $\bm{H}$ contains only two or three parameters, mainly the damaged elements, and is well conditioned, which is why the Gauss--Newton Hessian gives nearly the same outer gradient.

\paragraph{Outer gradient.}
We compare \eqref{eq:outer_grad} against central finite differences of $\widehat\Phi$, with the inner problem solved again for every perturbed $\chifield$, at iterates 1 and 17 of the run for damage at 4--\SI{6}{m} (further details regarding this numerical experiment are given in \cref{subsec:results}); at these iterates, $\mathcal F$ contains 3 of the 10 parameters. With the implicit part restricted to the free parameters, the two agree up to \SI{0.01}{\percent}, which lies within the accuracy of the finite-difference reference (about \SI{0.1}{\percent}, since each of its values requires a complete inner solve). The explicit part alone deviates by up to \SI{0.4}{\percent}, so the check resolves the implicit part; taken over all parameters, the implicit part gives errors of up to \SI{227}{\percent}.

\subsection{Results}
\label{subsec:results}
All runs use the settings of \cref{tab:settings} and the notation of \cref{subsec:setup}.

\paragraph{Homogeneous beam.}
\begin{figure}[tbp]
  \centering
  \includegraphics{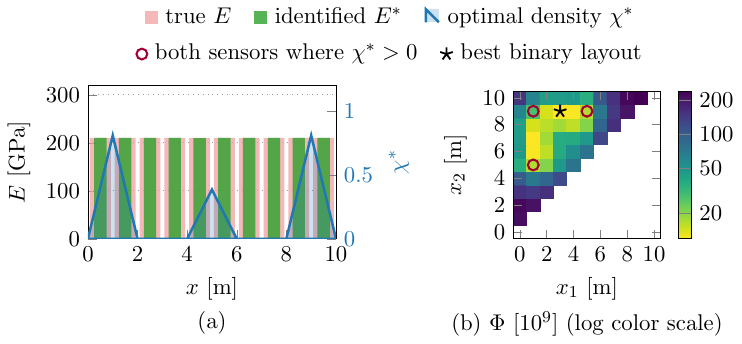}%
  \caption{Homogeneous beam: (a) identified modulus and optimal density, (b) $\Phi$ of every binary layout with two sensors, at the nodes $x_1<x_2$ (horizontal and vertical axis); each square is one layout, its colour the value of $\Phi$ (logarithmic scale); star: the best binary layout (sensors at $3$ and $\SI{9}{m}$), circles: the layouts with both sensors at nodes where $\chifield^*>0$ ($1$, $5$ and $\SI{9}{m}$). Panel (b) compares the density optimum with all binary layouts.}
  \label{fig:results_homogeneous}
\end{figure}
The optimal density is $0.81$ at $1$ and $\SI{9}{m}$ and $0.38$ at $\SI{5}{m}$, with $\Phi=1.183\cdot10^{10}$ (\cref{fig:results_homogeneous}a); bilevel runs with five further draws to obtain different $z$ give the same layout. The identification error of $E$ is \SI{0.028}{\percent} for this draw and \SI{0.007}{\percent} on average over the 20 draws with seeds 1--20; in 13 of them all elements remain at $p=1$, i.e., at the true modulus. The best of the 55 binary two-sensor layouts, $3$/$\SI{9}{m}$, has a \SI{0.6}{\percent} lower $\Phi$ (\cref{fig:results_homogeneous}b).

\paragraph{Binary completion.}
Rounding $\chifield^*$ to its two largest nodal values (one per sensor) and then moving single sensors to neighboring nodes while $\Phi$ decreases (binary completion) gives a binary layout at the cost of a few inner solves.
\begin{figure}[tbp]
  \centering
  \includegraphics{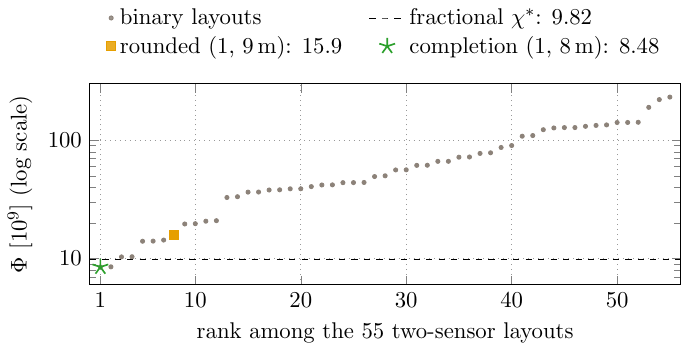}%
  \caption{Binary completion for the damaged beam: $\Phi$ of all binary two-sensor layouts, ranked, logarithmic vertical axis; marked: the fractional optimum $\chifield^*$, its rounding to $1$/$\SI{9}{m}$ and the completed layout $1$/$\SI{8}{m}$.}
  \label{fig:binary_layouts}
\end{figure}

For the damaged beam, the rounding $1$/$\SI{9}{m}$ ranks 8th, and one move gives $1$/$\SI{8}{m}$, the best of the 55 layouts and \SI{14}{\percent} below the fractional optimum (\cref{fig:binary_layouts}). For the homogeneous beam, two moves give $1$/$\SI{7}{m}$, the mirror image of the best layout $3$/$\SI{9}{m}$, whose $\Phi$ is lower by \SI{0.10}{\percent} only because the noise in the data $z$ carries over to $E^*$. Over the eight runs of this section with at most \SI{2}{\percent} noise, the completion reaches the best binary layout in six and the second best (within \SI{0.1}{\percent}) in the other two, with at most two moves.

\paragraph{Location of the damage.}
\begin{figure}[tbp]
  \centering
  \includegraphics{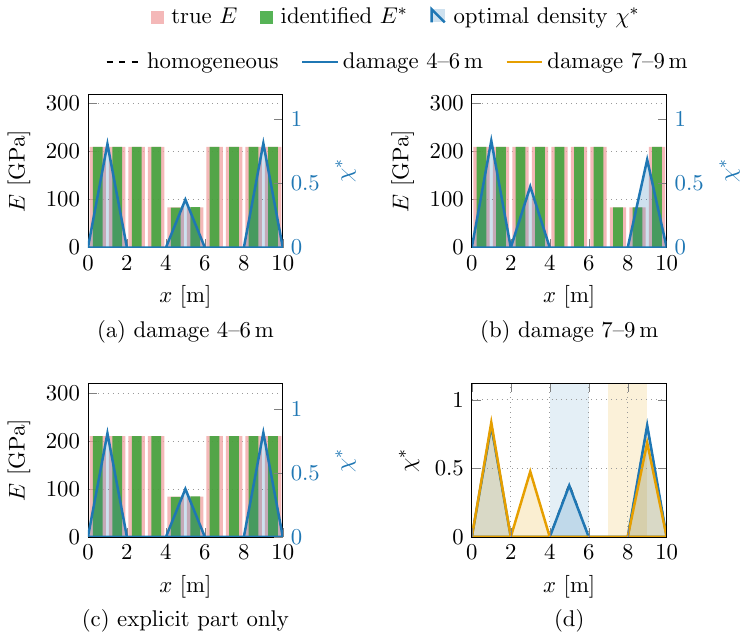}%
  \caption{Identified modulus and optimal density for (a) damage at 4--\SI{6}{m}, (b) damage at 7--\SI{9}{m}, (c) damage at 4--\SI{6}{m} with the explicit part of the gradient only; (d) optimal densities of (a), (b) and the homogeneous beam (the latter two coincide); all axes linear.}
  \label{fig:results_damage}
\end{figure}

\begin{figure}[tbp]
  \centering
  \includegraphics{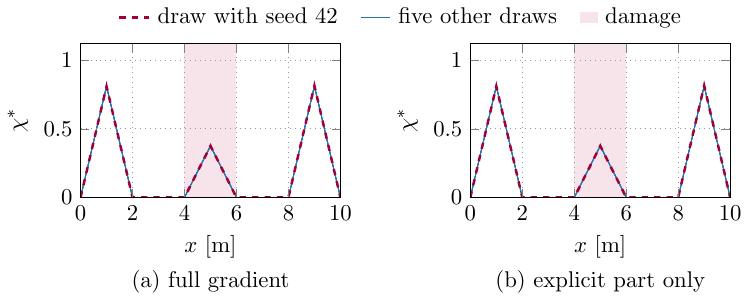}%
  \caption{Optimal densities for six noise draws, damage at 4--\SI{6}{m}: (a) full gradient, (b) explicit part only; thin lines: seeds 1--5, dashed: seed 42. All twelve densities agree to within $0.01$.}
  \label{fig:noise_draws}
\end{figure}

\begin{table}[tbp]
\centering
\caption{Optimal layouts at \SI{2}{\percent} noise for different simulated damage locations (notation of \cref{subsec:setup}). $\Phi$ at the true modulus; error: mean identification error over the 20 noise draws with seeds 1--20; six draws: bilevel runs with the draws with seeds 42 and 1--5 give the same layout.}
\label{tab:damage}
\footnotesize\setlength{\tabcolsep}{3pt}
\begin{tabular}{@{}llccc@{}}
\toprule
case & optimal density & $\Phi$ at true $E$ & error & six draws \\
\midrule
homogeneous & 0.81/0.38/0.81 at 1/5/9\,m & $1.183\cdot10^{10}$ & \SI{0.007}{\percent} & same \\
damage 4--\SI{6}{m} & 0.81/0.38/0.81 at 1/5/9\,m & $9.823\cdot10^{9}$ & \SI{0.07}{\percent} & same \\
damage 4--\SI{6}{m}, explicit part & 0.81/0.38/0.81 at 1/5/9\,m & $9.823\cdot10^{9}$ & \SI{0.07}{\percent} & same \\
damage 7--\SI{9}{m} & 0.84/0.48/0.69 at 1/3/9\,m & $8.889\cdot10^{9}$ & \SI{0.10}{\percent} & same \\
\bottomrule
\end{tabular}
\end{table}
As is visible in \cref{fig:results_damage} and \cref{tab:damage}, the optimal layout depends on the location of the damage: For damage at 4--\SI{6}{m} it yields the same layout as for the homogeneous beam, since this damage is also symmetric about the midspan; for damage at 7--\SI{9}{m} the middle sensor density moves from 5 to \SI{3}{m}. In both cases, bilevel runs with five further draws give the same layout, with densities within $0.01$ (\cref{fig:noise_draws} for damage at 4--\SI{6}{m}). For damage at 4--\SI{6}{m}, the explicit part of the gradient alone gives the same layout and error for all six draws (\cref{fig:results_damage}c, \cref{fig:noise_draws}b), since the implicit part at $\chifield^*$ is at most \SI{0.5}{\percent} of the explicit part (no noise and four draws). Neglecting the bounds and the regularization, the implicit part has, to first order in the noise, zero mean and a random direction, i.e., it only fits the layout to the particular noise realization; it remains small because the parameters held at the bound $p=1$ do not respond to the noise.

For damage at 7--\SI{9}{m}, the run stops at the density 0.84/0.48/0.69 at 1/3/9\,m (cf.\ \cref{tab:damage}), although the binary layout $1$/$\SI{9}{m}$ has a \SI{30}{\percent} lower $\Phi$ at the true modulus, because $\widehat\Phi$ first rises on the straight line between them. This does no harm: this density identifies the modulus better (mean error over a separate set of 20 draws \SI{0.095}{\percent} against \SI{0.144}{\percent}). The reason is that $\Phi$ does not account for the bound $p\le1$: With $1$/$\SI{9}{m}$, which has no sensor between $1$ and $\SI{9}{m}$, healthy elements between $2$ and $\SI{5}{m}$ leave the bound more often (in 12 against 5 of 20 draws) and cause \SI{83}{\percent} of the difference in the mean squared error of $\bm{p}^*$.

\begin{figure}[tbp]
  \centering
  \includegraphics{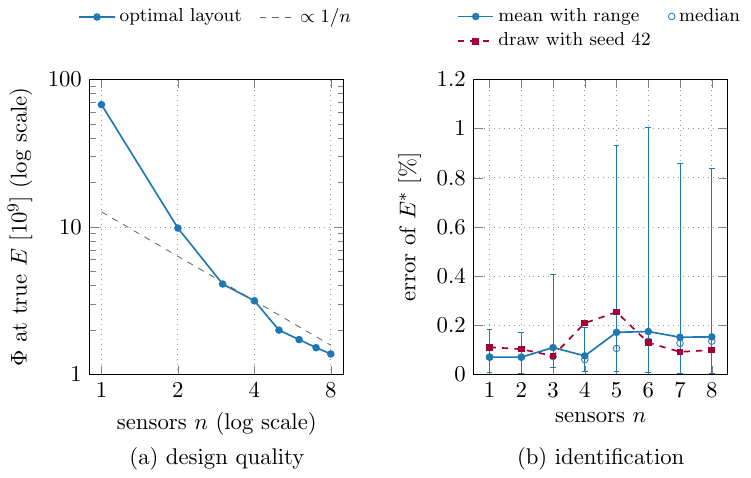}%
  \caption{Benefit of more sensors: (a) $\Phi$ of the optimal layouts at the true $E$, with a $1/n$ reference line, both axes logarithmic, (b) error of $E^*$ over 20 noise draws: mean with range, median, and the noise draw with seed 42; both axes linear.}
  \label{fig:marginal_gain}
\end{figure}

\paragraph{Sensor budget.}
\begin{figure}[tbp]
  \centering
  \includegraphics{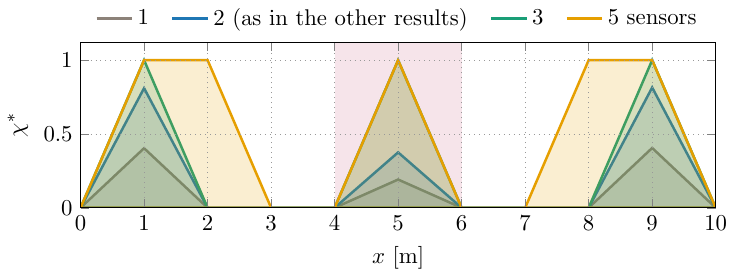}%
  \caption{Optimal densities for one, two, three and five sensors, damaged beam (damage at 4--\SI{6}{m}, shaded).}
  \label{fig:results_budget}
\end{figure}
As can be determined from \cref{fig:results_budget}, for one, three and five sensors, the optimal densities are $0.40$/$0.19$/$0.41$ at $1$/$5$/$\SI{9}{m}$, binary at $1$/$5$/$\SI{9}{m}$ and binary at $1$/$2$/$5$/$8$/$\SI{9}{m}$, respectively. For one sensor, $\varepsilon$ is not small compared with the smallest eigenvalue of $\bm{F}$ ($2.7\cdot10^{-11}$\,$\mathrm{m^3\,s}$), so $\Phi$ depends on $\varepsilon$, whereas the best position of a single binary sensor does not (\SI{4}{m} for every $\varepsilon$ from $0$ to $10^{-10}$\,$\mathrm{m^3\,s}$). Spreading the sensor over three nodes raises the two smallest eigenvalues of $\bm{F}$ about fivefold and gives a 2.2 times lower $\Phi$ than every single binary sensor. With one sensor, $\bm F$ is thus nearly singular, and the criterion prefers to spread the budget, although such a fractional density cannot be realized by a single sensor. To quantify the gain of additional sensors, we evaluated the optimal layouts for 1--8 sensors at the true modulus, where $\Phi$ does not depend on the noise, and identified $E$ for the 20 noise draws with seeds 1--20 (\cref{fig:marginal_gain}). With $n$ as the number of sensors, $\Phi$ decreases with every additional sensor, by a factor of 49 from one to eight sensors. The identification error does not decrease (mean 0.07--\SI{0.18}{\percent} for every budget): With more sensors, the error in the damaged elements decreases by about \SI{40}{\percent}, but the misfit grows while the threshold $\alpha|\Omega_k|$ stays fixed, so fewer healthy elements remain at the bound $p=1$ (all 8 for one sensor, 7.0 on average for five to eight sensors), and the elements that leave the bound carry an error. The design criterion thus keeps improving with the budget, whereas the identification error at \SI{2}{\percent} noise is already small with one sensor. The noise draw with seed 42, which is used for all other results, gives identification errors of 0.08--\SI{0.25}{\percent} (dashed line in \cref{fig:marginal_gain}b). Among the 21 errors per budget, i.e., together with the draws with seeds 1--20, it gives the largest error for four sensors and otherwise an error between the fourth largest and about the median. The errors reported for seed 42 are therefore typical or larger than typical, not optimistic.

\paragraph{Noise level.}
\begin{figure}[tbp]
  \centering
  \includegraphics{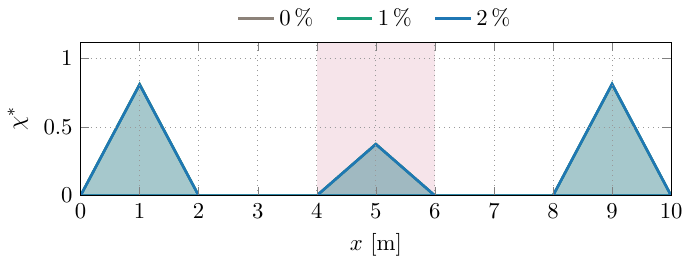}%
  \caption{Optimal densities for $0$, $1$ and $\SI{2}{\percent}$ noise, damage at 4--\SI{6}{m}; the three densities coincide.}
  \label{fig:results_noise}
\end{figure}
Between $0$ and \SI{2}{\percent} noise, the layout stays $0.81$/$0.38$/$0.81$ at $1$/$5$/$\SI{9}{m}$ (\cref{fig:results_noise}), while the identification error grows from \SI{0.001}{\percent} to \SI{0.10}{\percent}.

\begin{figure}[tbp]
  \centering
  \includegraphics{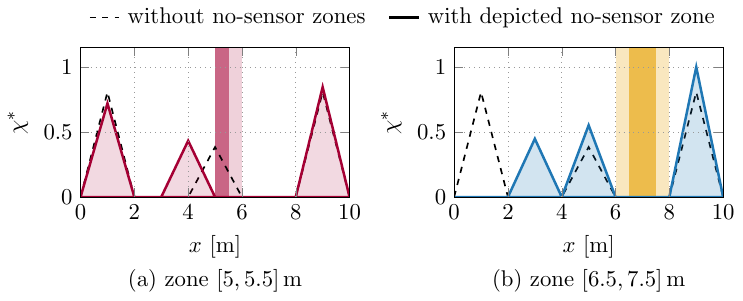}%
  \caption{Optimal densities of the homogeneous beam without a no-sensor zone and with (a) the no-sensor zone $[5,5.5]$\,m, (b) the no-sensor zone $[6.5,7.5]$\,m (dark shading: the no-sensor zone itself; light shading: the elements up to the nodes it blocks), imposed by the projection.}
  \label{fig:no_sensor_zone}
\end{figure}

\paragraph{No-sensor zones.}
With the no-sensor zones $[5,5.5]$\,m and $[6.5,7.5]$\,m of \cref{subsec:physical_constraints}, imposed one at a time, the density is zero in the zone and the budget is met to $10^{-14}$ in every iterate (\cref{fig:no_sensor_zone}). Since $\chifield$ is piecewise linear, each zone is widened to whole elements, $[5,6]$\,m and $[6,8]$\,m, which blocks the nodes at $5$ and $\SI{6}{m}$ and at $6$, $7$ and $\SI{8}{m}$. Without a zone, the optimal layout is $0.81$/$0.38$/$0.81$ at $1$/$5$/$\SI{9}{m}$. The zone $[5,5.5]$\,m excludes \SI{5}{m}, and its share moves to \SI{4}{m} ($0.72$/$0.43$/$0.85$ at $1$/$4$/$\SI{9}{m}$, with a \SI{2.0}{\percent} higher $\Phi$). The zone $[6.5,7.5]$\,m blocks only nodes that are empty without a zone, yet the run ends at $0.45$/$0.55$/$1.00$ at $3$/$5$/$\SI{9}{m}$, with a \SI{0.4}{\percent} lower $\Phi$. Since the two runs differ only in the initial density, which is projected onto the admissible set, the run without a zone ends at a local minimum, \SI{0.6}{\percent} above the best binary layout $3$/$\SI{9}{m}$. Such local minima are a side effect of SIMP: At $r=3$ the gradient contains the factor $r\chifield^{r-1}$ and vanishes wherever $\chifield=0$, so the optimizer does not see the benefit of a sensor at an empty node.

\paragraph{Model error.}
With data from a finer model, the full and the explicit-only gradient still give the same layout, and the identification error is almost entirely model bias. We refer the interested reader to \cref{app:model_error} for more information.

\FloatBarrier   %
\section{Conclusion}
\label{sec:conclusion}

In this paper, we formulated optimal sensor placement for the parameter identification of an Euler--Bernoulli beam as a bilevel problem: The inner problem identifies the damage, modelled by changes in the Young's modulus, from measurements weighted by a sensor density, and the outer problem minimizes the trace of the inverse of the Fisher information matrix (A-optimality criterion) over this density under a sensor budget and no-sensor zones. The main contribution is a complete set of continuous adjoint-based derivatives for both levels: the inner gradient from one adjoint solve, the sensitivities from the tangent linear model, the derivative of the criterion with respect to the parameters from a second-order adjoint, and the exact inner Hessian from the first-order adjoint. With the implicit function theorem on the free parameters, they give the full outer gradient, and all derivatives agree with finite differences. The projected gradient method satisfies the budget and the no-sensor zones exactly in every iterate, and a binary completion turns the optimal density into a binary layout with few additional inner solves.

The numerical experiments then implement a discretized version of the continuous equations and yield optimized layouts that depend on the location of the damage and on the budget, but not on the noise realization. With the regularization towards the healthy state, the modulus is identified to about \SI{0.1}{\percent} at \SI{2}{\percent} noise, already with one sensor; more sensors lower the design criterion further, but not the identification error. The implicit part of the outer gradient is below \SI{1}{\percent} of the explicit part, so the explicit part alone gives the same layouts.

Future work includes the mean of the criterion over several noise realizations, to which the derivatives of this paper carry over term by term, and model error in the boundary conditions, e.g., partly clamped supports, for which the identified modulus depends systematically on the layout. The approach can also be extended to more detailed structural models, e.g., Timoshenko beams and Kirchhoff or Reissner--Mindlin plates, at a higher computational cost.
\section*{Acknowledgments}
This work is part of dtec.bw -- Digitalization and Technology Research Center of the Bundeswehr within project ``Digi\-tali\-sierung von Infrastrukturbau\-werken zur Bau\-werks\-über\-wachung: Structural Health Monitoring''. dtec.bw is funded by the European Union~-- NextGenerationEU.

\begin{appendices}
\crefalias{section}{appendix}   %

\section{Derivation of the first-order adjoint system}
\label{app:first_order_adjoint}

This appendix derives the first-order adjoint system \eqref{eq:adjoint_1st} and the gradient \eqref{eq:inner_grad} of the inner objective (\cref{subsec:first_order_adjoint}). We start from the inner objective $J$ in \eqref{eq:inner_J}, the state equations \eqref{eq:mixed_strong} with zero initial conditions and the boundary conditions $w=0$ on $\Gamma_w$ and $M=0$ on $\Gamma_M$ (\cref{subsec:beam}), and the Lagrangian $\mathcal L_1$ in \eqref{eq:lagrangian_1st}. The goal is to choose the adjoint fields such that the derivative of $J$ does not contain the sensitivities, so that one adjoint solve gives the derivative in every direction $\delta E$, instead of one TLM solve per direction. We give the steps of the derivation and the result of each integration by parts, but omit routine intermediate computations. The derivation is formal for smooth $E$; the result is written with the form $b$ of \eqref{eq:bform}, which also holds for piecewise-constant $E$ (\cref{subsec:beam}).

If $(w,M)$ solves \eqref{eq:mixed_strong}, the bracket in \eqref{eq:lagrangian_1st} vanishes, so
\[
  J(E)=\mathcal L_1(E,w,M,\lambda_w,\lambda_M)\quad\text{for all }(\lambda_w,\lambda_M).
\]
By the chain rule,
\begin{equation}
  \dd J[\delta E]=\partial_E\mathcal L_1[\delta E]+\partial_w\mathcal L_1[s_w]+\partial_M\mathcal L_1[s_M],
  \label{eq:app_chain1}
\end{equation}
where $\partial_E,\partial_w,\partial_M$ denote the partial derivatives of $\mathcal L_1$ in the indicated directions, and $(s_w,s_M)=(s_w[\delta E],s_M[\delta E])$ are the sensitivities of \cref{subsec:tlm}. The adjoint fields are chosen such that $\partial_w\mathcal L_1[\delta w]=0$ and $\partial_M\mathcal L_1[\delta M]=0$ for all variations $(\delta w,\delta M)$ with zero initial values and the boundary conditions of $(w,M)$; then the sensitivities drop out of \eqref{eq:app_chain1}.
The next two paragraphs determine $\lambda_w$ and $\lambda_M$ from these two conditions. In each, the derivative of $\mathcal L_1$ is integrated by parts until the variation carries no derivatives; the integral then gives the adjoint equation by the fundamental lemma of the calculus of variations, and the terms at $t=T$ and at $x=0$ and $x=L$ give the final and boundary conditions of the adjoint fields. The last paragraph evaluates the remaining term $\partial_E\mathcal L_1[\delta E]$, which gives the gradient.

\emph{Variation of $\mathcal L_1$ with respect to $w$.} We have
\[
  \partial_w\mathcal L_1[\delta w]=\int_0^T\!\!\int_\Omega\Bigl[\chifield_\text{phys}(w-z)\,\delta w+\rho A_r\,\lambda_w\,\delta\ddot w+EI\,\lambda_M\,\delta w''\Bigr]\dd x\,\dd t .
\]
Integration by parts twice in $t$ and twice in $x$ gives
\begin{equation}
  \begin{aligned}
  \int_0^T\lambda_w\,\delta\ddot w\,\dd t&=\bigl[\lambda_w\,\delta\dot w-\dot\lambda_w\,\delta w\bigr]_{t=0}^{t=T}+\int_0^T\ddot\lambda_w\,\delta w\,\dd t,\\
  \int_\Omega EI\,\lambda_M\,\delta w''\,\dd x&=\bigl[EI\,\lambda_M\,\delta w'-(EI\,\lambda_M)'\,\delta w\bigr]_{x=0}^{x=L}+\int_\Omega(EI\,\lambda_M)''\,\delta w\,\dd x .
  \end{aligned}
  \label{eq:app_ibp_w}
\end{equation}
The terms at $t=0$ vanish because $\delta w(\cdot,0)=\delta\dot w(\cdot,0)=0$. Since $\delta w(\cdot,T)$ and $\delta\dot w(\cdot,T)$ are arbitrary, the terms at $t=T$ vanish for all $\delta w$ only if $\lambda_w(\cdot,T)=\dot\lambda_w(\cdot,T)=0$. Similarly, $\delta w=0$ at $x=0$ and $x=L$, since $\Gamma_w=\{0,L\}$, whereas $\delta w'$ is arbitrary there, so the terms at $x=0$ and $x=L$ vanish for all $\delta w$ only if $\lambda_M=0$ there, i.e., on $\Gamma_M=\{0,L\}$.  Hence
\[
  \partial_w\mathcal L_1[\delta w]=\int_0^T\!\!\int_\Omega\bigl[\chifield_\text{phys}(w-z)+\rho A_r\,\ddot\lambda_w+(EI\,\lambda_M)''\bigr]\,\delta w\,\dd x\,\dd t ,
\]
and, since $\delta w$ is arbitrary in $\Omega\times(0,T)$, the fundamental lemma of the calculus of variations gives \eqref{eq:adj1_w}.

\emph{Variation of $\mathcal L_1$ with respect to $M$.} Integration by parts twice in $x$ gives
\begin{equation}
  \begin{aligned}
  \partial_M\mathcal L_1[\delta M]&=\int_0^T\!\!\int_\Omega\bigl(\lambda_M\,\delta M-\lambda_w\,\delta M''\bigr)\dd x\,\dd t\\
  &=\int_0^T\!\!\int_\Omega\bigl(\lambda_M-\lambda_w''\bigr)\,\delta M\,\dd x\,\dd t-\int_0^T\bigl[\lambda_w\,\delta M'-\lambda_w'\,\delta M\bigr]_{x=0}^{x=L}\dd t .
  \end{aligned}
  \label{eq:app_ibp_M}
\end{equation}
Here $\delta M=0$ at $x=0$ and $x=L$, since $\Gamma_M=\{0,L\}$, whereas $\delta M'$ is arbitrary there, so the boundary term vanishes for all $\delta M$ only if $\lambda_w=0$ at $x=0$ and $x=L$, i.e., on $\Gamma_w$;  the fundamental lemma then gives \eqref{eq:adj1_M}. Since $M$ carries no time derivative, no further final condition arises. Thus, $\lambda_w=0$ on $\Gamma_w$ and $\lambda_M=0$ on $\Gamma_M$, i.e., $(\lambda_w,\lambda_M)$ satisfies the boundary conditions 
of $(w,M)$, and $(\lambda_w(\cdot,t),\lambda_M(\cdot,t))\in V_w\times V_M$ with the spaces \eqref{eq:spaces}.

\emph{Gradient.} With \eqref{eq:adjoint_1st}, the last two terms of \eqref{eq:app_chain1} vanish, and $E$ enters $\mathcal L_1$ only through $\lambda_M EI\,w''$ and $\mathcal R$:
\[
  \dd J[\delta E]=\int_0^T\!\!\int_\Omega\delta E\,I\,w''\,\lambda_M\,\dd x\,\dd t+\mathcal R'(E)[\delta E]
\]
with $\mathcal R'(E)[\delta E]=-(\alpha/E_\text{ref})\int_\Omega\delta E\,\dd x$. One integration by parts in $x$ gives
\[
  \int_\Omega\delta E\,I\,w''\,\lambda_M\,\dd x=-\int_\Omega I\,w'\,(\delta E\,\lambda_M)'\,\dd x=b(\delta E;\,w,\lambda_M)
\]
since the boundary term $\bigl[\delta E\,I\,w'\,\lambda_M\bigr]_0^L$ vanishes ($\lambda_M=0$ on $\Gamma_M$). This is \eqref{eq:inner_grad}; for $\delta E=E_\text{ref}\mathbbm 1_{\Omega_k}$, $\mathcal R'(E)[\delta E]=-\alpha|\Omega_k|$.

\section{Derivation of the second-order adjoint system}
\label{app:second_order_adjoint}

This appendix derives the second-order adjoint system \eqref{eq:soa_system} and the formula \eqref{eq:implicit_grad} of \cref{subsec:second_order_adjoint} for $\partial\Phi/\partial p_m$, the derivative of the outer objective at fixed $\chifield$ that the implicit part of the outer gradient needs. The goal is to obtain it without the second derivatives $\partial s_w^{(j)}/\partial p_m$ of the state. The steps are those of \cref{app:first_order_adjoint}, with $\Phi$  in \eqref{eq:a_opt} in place of $J$ and the $N_p$ TLMs \eqref{eq:tlm} for the directions $\delta E=E_\text{ref}\mathbbm 1_{\Omega_j}$, $j=1,\dots,N_p$, as constraints, i.e., we start from the Lagrangian $\mathcal L_2$ in \eqref{eq:lagrangian_2nd}. 

At fixed $\chifield$, $\Phi$ depends on $\bm{p}$ only through the sensitivities. We first compute the variation of $\Phi$ with respect to the sensitivities, which gives the sources $\xi^{(j)}$ of the adjoint problems, then derive the second-order adjoint system, and finally the gradient. As in \cref{app:first_order_adjoint}, only the steps and the results of the integrations by parts are given.

\emph{Variation of $\Phi$.} Since $\delta\bm F_\varepsilon=\delta\bm F$, differentiating $\bm F_\varepsilon\bm F_\varepsilon^{-1}=\bm I_d$ gives $\delta(\bm F_\varepsilon^{-1})=-\bm F_\varepsilon^{-1}\,\delta\bm F\,\bm F_\varepsilon^{-1}$, and the cyclic invariance of the trace gives
\[
  \begin{gathered}
  \delta\Phi=-\tr\bigl(\bm F_\varepsilon^{-2}\,\delta\bm F\bigr)=-\sum_{j,k=1}^{N_p}\bigl(\bm F_\varepsilon^{-2}\bigr)_{jk}\,\delta F_{jk},\\
  \delta F_{jk}=\int_0^T\!\!\int_\Omega\chifield_\text{phys}\bigl(\delta s_w^{(j)}s_w^{(k)}+s_w^{(j)}\delta s_w^{(k)}\bigr)\dd x\,\dd t,
  \end{gathered}
\]
where the symmetry of $\bm F_\varepsilon^{-2}$ is used in the second equality. Exchanging $j$ and $k$ in the second part of $\delta F_{jk}$ and using this symmetry again shows that both parts contribute equally, so
\[
  \delta\Phi=-2\sum_{j=1}^{N_p}\int_0^T\!\!\int_\Omega\chifield_\text{phys}\Bigl(\sum_{k=1}^{N_p}\bigl(\bm F_\varepsilon^{-2}\bigr)_{jk}s_w^{(k)}\Bigr)\delta s_w^{(j)}\,\dd x\,\dd t ,
\]
which is \eqref{eq:soa_source} written in components, since the $j$-th component of $\bm F_\varepsilon^{-2}\bm s$ is $\sum_{k=1}^{N_p}(\bm F_\varepsilon^{-2})_{jk}s_w^{(k)}$.

\emph{Second-order adjoint system.} If the sensitivities solve the TLMs, $\Phi=\mathcal L_2$ for all multipliers, and
\begin{equation}
  \begin{split}
  \frac{\partial\Phi}{\partial p_m}={}&\partial_{p_m}\mathcal L_2+\partial_w\mathcal L_2\bigl[s_w^{(m)}\bigr]\\
  &+\sum_{j=1}^{N_p}\Bigl(\partial_{s_w^{(j)}}\mathcal L_2\Bigl[\frac{\partial s_w^{(j)}}{\partial p_m}\Bigr]+\partial_{s_M^{(j)}}\mathcal L_2\Bigl[\frac{\partial s_M^{(j)}}{\partial p_m}\Bigr]\Bigr).
  \end{split}
  \label{eq:app_chain2}
\end{equation}
For each $j$, the variations of $\mathcal L_2$ with respect to $s_w^{(j)}$ and $s_M^{(j)}$ have the form of the variations of $\mathcal L_1$ with respect to $w$ and $M$, because the TLM has the operator of the forward problem: $(\mu_w^{(j)},\mu_M^{(j)})$ takes the place of $(\lambda_w,\lambda_M)$ and, by \eqref{eq:soa_source}, $\xi^{(j)}$ that of $\chifield_\text{phys}(w-z)$. The integrations by parts \eqref{eq:app_ibp_w} and \eqref{eq:app_ibp_M} of \cref{app:first_order_adjoint}  therefore give the final conditions $\mu_w^{(j)}(\cdot,T)=\dot\mu_w^{(j)}(\cdot,T)=0$, the boundary conditions of $(w,M)$ and, by the fundamental lemma, \eqref{eq:soa_system}. With these multipliers, the sum in \eqref{eq:app_chain2} vanishes, so the second-order sensitivities $\partial s_w^{(j)}/\partial p_m$ are not needed.

\emph{Gradient.} The parameter $p_m$ enters $\mathcal L_2$ explicitly through the coefficient $EI$, with $\partial E/\partial p_m=E_\text{ref}\mathbbm 1_{\Omega_m}$, and $w$ enters through the source $E_\text{ref}I\,w''\mathbbm 1_{\Omega_j}$, with the known derivative $\partial w/\partial p_m=s_w^{(m)}$. The remaining terms of \eqref{eq:app_chain2} are therefore
\[
  \frac{\partial\Phi}{\partial p_m}=\sum_{j=1}^{N_p}\int_0^T\!\!\int_\Omega\mu_M^{(j)}\,E_\text{ref}\,I\bigl(\mathbbm 1_{\Omega_m}s_w^{(j)\prime\prime}+\mathbbm 1_{\Omega_j}s_w^{(m)\prime\prime}\bigr)\dd x\,\dd t .
\]
One integration by parts in $x$ as in \cref{app:first_order_adjoint}, with $\mu_M^{(j)}=0$ on $\Gamma_M$, turns the two terms into $b(E_\text{ref}\mathbbm 1_{\Omega_m};\,s_w^{(j)},\mu_M^{(j)})$ (Term~1) and $b(E_\text{ref}\mathbbm 1_{\Omega_j};\,s_w^{(m)},\mu_M^{(j)})$ (Term~2), which is \eqref{eq:implicit_grad}.

\section{Comparison of $L^1$- and $L^2$-type regularization}
\label{app:comparison_regularization}

Instead of the $L^1$-type regularization \eqref{eq:reg}, a very common choice in optimization and inverse problems is an $L^2$-type regularization, also called Tikhonov-type regularization \cite{Boyd2004,KaltenbacherNeubauerScherzer2008}. Centered at the healthy state like \eqref{eq:reg}, it reads
\begin{align}
  \mathcal R_2(E)\coloneqq\frac\alpha2\int_\Omega\left(1-\frac{E}{E_\text{ref}}\right)^2\,\dd x=\frac\alpha2\norm{1-p}_{L^2(\Omega)}^2.
  \label{eq:reg_l2}
\end{align}
Both regularizations vanish only at the healthy state $p=1$. The derivative of $\mathcal R_2$ with respect to $p_k$, $-\alpha\int_{\Omega_k}(1-p)\,\dd x$, tends to zero as $p_k\to1$, so $\mathcal R_2$ does not hold a healthy element exactly at $p=1$, whereas \eqref{eq:reg} does unless the derivative of the data misfit exceeds $\alpha|\Omega_k|$ (\cref{subsec:measurement}).

We compare the two regularizations in three tests, with $\alpha=10^{-8}$ for \eqref{eq:reg}, as in \cref{sec:results}, and $\alpha=7.2208\cdot10^{-12}$ for \eqref{eq:reg_l2}, a value on the plateau of low errors of a sweep over $\alpha$. The error is the mean relative $L^2$ error of the identified modulus over a separate set of 20 noise draws.

\paragraph{Exactly healthy elements.}
At two fixed layouts, the optimal density 0.81/0.38/0.81 at 1/5/9\,m for damage at 4--\SI{6}{m} and the binary layout $1$/$\SI{9}{m}$ for damage at 7--\SI{9}{m}, the error is \SI{0.09}{\percent} and \SI{0.14}{\percent} with the linear term \eqref{eq:reg}, against \SI{1.56}{\percent} and \SI{1.80}{\percent} with the quadratic term \eqref{eq:reg_l2}. This test favors the linear term, since the true healthy elements are exactly at the bound $p=1$, at which the linear term holds them.

\paragraph{Nearly healthy elements.}
To remove the advantage of the above test, the healthy elements are made slightly softer, by at most a fraction $\zeta\in[0,1)$ of their stiffness: Their true parameters are $p_k=1-\zeta v_k$ with $v_k$ drawn uniformly from $[0,1]$. The damaged elements are unchanged, and five such moduli are drawn. At the same layouts, the quadratic term still gives 3.2--3.5 times the error of the linear term for $\zeta=\SI{2}{\percent}$ and about twice for $\zeta=\SI{5}{\percent}$. The error of the linear term is then mainly a bias of the size of the softening, since it holds most healthy elements at $p=1$.

\paragraph{Designed layouts.}

Bilevel runs with each term for the seven noise draws of \cref{sec:results} (noise-free and seeds 42 and 1--5) confirm that the linear term gives the lower error also when the layout is designed: For $\zeta=\SI{2}{\percent}$, the quadratic term gives 3.6--3.9 times the error of the linear term, and the linear term gives the lower error for all seven data sets. Moreover, for $\zeta=0$, runs with the quadratic term stopped at a local minimum, i.e., a layout found in another run with this term had a lower $\widehat\Phi$ on the same data, in 2 and 5 of the seven runs for damage at 4--\SI{6}{m} and 7--\SI{9}{m}, respectively; with the linear term this did not happen, apart from the stop at the density 0.84/0.48/0.69 at 1/3/9\,m described in \cref{subsec:results}.

\section{Model error}
\label{app:model_error}
In \cref{sec:results}, the data are generated with the same model and discretization as used in the identification (\cref{subsec:setup}). To include model error, we generate the data with 40 elements and identify $E$ with 10 elements, for damage at 5--\SI{6}{m}, which the coarse model can represent, and on 4.5--\SI{5.5}{m}, which it cannot; the error is measured against the element averages of the true modulus. In both cases, the full and the explicit-only gradient give the same layout for all seven data sets (densities within $0.004$), so the implicit part does not change the design under model error either. The mean error over a separate set of 20 draws is \SI{1.05}{\percent} and \SI{7.0}{\percent}; it is almost entirely bias, since the errors without noise are nearly the same. For damage at 4.5--\SI{5.5}{m}, the coarse model spreads the damage over two elements, whose error is \SI{18}{\percent}, against \SI{3.8}{\percent} in the healthy elements.
\end{appendices}

\bibliography{references}

\begin{thebibliography}{40}
\providecommand{\natexlab}[1]{#1}
\providecommand{\url}[1]{\texttt{#1}}
\expandafter\ifx\csname urlstyle\endcsname\relax
  \providecommand{\doi}[1]{doi: #1}\else
  \providecommand{\doi}{doi: \begingroup \urlstyle{rm}\Url}\fi

\bibitem[Alexanderian(2021)]{Alexanderian2021}
A.~Alexanderian.
\newblock Optimal experimental design for infinite-dimensional {Bayesian}
  inverse problems governed by {PDE}s: A review.
\newblock \emph{Inverse Problems}, 37\penalty0 (4):\penalty0 043001, 2021.
\newblock \doi{10.1088/1361-6420/abe10c}.

\bibitem[Alexanderian et~al.(2016)Alexanderian, Petra, Stadler, and
  Ghattas]{Alexanderian2016}
A.~Alexanderian, N.~Petra, G.~Stadler, and O.~Ghattas.
\newblock A fast and scalable method for {A}-optimal design of experiments for
  infinite-dimensional {Bayesian} nonlinear inverse problems.
\newblock \emph{SIAM Journal on Scientific Computing}, 38\penalty0
  (1):\penalty0 A243--A272, 2016.
\newblock \doi{10.1137/140992564}.

\bibitem[Ambrosio et~al.(2000)Ambrosio, Fusco, and
  Pallara]{AmbrosioFuscoPallara2000}
L.~Ambrosio, N.~Fusco, and D.~Pallara.
\newblock \emph{Functions of Bounded Variation and Free Discontinuity
  Problems}.
\newblock Oxford University Press, Oxford, 2000.
\newblock \doi{10.1093/oso/9780198502456.001.0001}.

\bibitem[Atkinson and Donev(1992)]{AtkinsonDonev1992}
A.~Atkinson and A.~Donev.
\newblock \emph{Optimum Experimental Designs}.
\newblock Oxford University Press, Oxford, 1992.
\newblock \doi{10.1093/oso/9780198522546.001.0001}.

\bibitem[Attia et~al.(2025)Attia, Leyffer, and Munson]{Attia2025}
A.~Attia, S.~Leyffer, and T.S.~Munson.
\newblock Robust {A}-optimal experimental design for sensor placement in
  {Bayesian} linear inverse problems.
\newblock \emph{SIAM/ASA Journal on Uncertainty Quantification}, 13\penalty0
  (2):\penalty0 744--774, 2025.
\newblock \doi{10.1137/24M1667543}.

\bibitem[Baratta et~al.(2023)Baratta, Dean, Dokken, Habera, Hale, Richardson,
  Rognes, Scroggs, Sime, and Wells]{Baratta2023}
I.A.~Baratta, J.P.~Dean, J.S.~Dokken, M.~Habera, J.S.~Hale, C.N.~Richardson,
  M.E.~Rognes, M.W.~Scroggs, N.~Sime, and G.N.~Wells.
\newblock {DOLFINx}: The next generation {FEniCS} problem solving environment.
\newblock 2023.
\newblock \doi{10.5281/zenodo.10447666}.

\bibitem[Bends{\o}e(1989)]{Bendsoe1989}
M.P.~Bends{\o}e.
\newblock Optimal shape design as a material distribution problem.
\newblock \emph{Structural Optimization}, 1\penalty0 (4):\penalty0 193--202,
  1989.
\newblock \doi{10.1007/BF01650949}.

\bibitem[Boyd and Vandenberghe(2004)]{Boyd2004}
S.~Boyd and L.~Vandenberghe.
\newblock \emph{Convex Optimization}.
\newblock Cambridge University Press, Cambridge, 2004.
\newblock \doi{10.1017/CBO9780511804441}.

\bibitem[Brent(1973)]{Brent1973}
R.P.~Brent.
\newblock \emph{Algorithms for Minimization without Derivatives}.
\newblock Prentice-Hall, Englewood Cliffs, NJ, 1973.

\bibitem[Byrd et~al.(1995)Byrd, Lu, Nocedal, and Zhu]{ByrdLuNocedalZhu1995}
R.H.~Byrd, P.~Lu, J.~Nocedal, and C.~Zhu.
\newblock A limited memory algorithm for bound constrained optimization.
\newblock \emph{SIAM Journal on Scientific Computing}, 16\penalty0
  (5):\penalty0 1190--1208, 1995.
\newblock \doi{10.1137/0916069}.

\bibitem[Chaloner and Verdinelli(1995)]{Chaloner1995}
K.~Chaloner and I.~Verdinelli.
\newblock Bayesian experimental design: A review.
\newblock \emph{Statistical Science}, 10\penalty0 (3):\penalty0 273--304, 1995.
\newblock \doi{10.1214/ss/1177009939}.

\bibitem[Ciarlet(2002)]{Ciarlet2002}
P.G.~Ciarlet.
\newblock \emph{The Finite Element Method for Elliptic Problems}, volume~40 of
  \emph{Classics in Applied Mathematics}.
\newblock Society for Industrial and Applied Mathematics, 2002.
\newblock \doi{10.1137/1.9780898719208}.

\bibitem[Cramér(1946)]{Cramer1946}
H.~Cramér.
\newblock \emph{Mathematical Methods of Statistics}.
\newblock Number~9 in Princeton Mathematical Series. Princeton University
  Press, Princeton, NJ, 1946.

\bibitem[Dempe(2020)]{Dempe2020}
S.~Dempe.
\newblock Bilevel optimization: Theory, algorithms, applications and a
  bibliography.
\newblock In S.~Dempe and A.~Zemkoho, editors, \emph{Bilevel Optimization:
  Advances and Next Challenges}, volume 161 of \emph{Springer Optimization and
  Its Applications}, chapter~20, pages 581--672. Springer, Cham, 2020.
\newblock \doi{10.1007/978-3-030-52119-6_20}.

\bibitem[Doebling et~al.(1998)Doebling, Farrar, and Prime]{Doebling1998}
S.W.~Doebling, C.R.~Farrar, and M.B.~Prime.
\newblock A summary review of vibration-based damage identification methods.
\newblock \emph{Shock and Vibration Digest}, 30\penalty0 (2):\penalty0 91--105,
  1998.
\newblock \doi{10.1177/058310249803000201}.

\bibitem[Engl et~al.(1996)Engl, Hanke, and Neubauer]{EnglHankeNeubauer1996}
H.W.~Engl, M.~Hanke, and A.~Neubauer.
\newblock \emph{Regularization of Inverse Problems}, volume 375 of
  \emph{Mathematics and Its Applications}.
\newblock Kluwer Academic Publishers, Dordrecht, 1996.

\bibitem[Farrar and Worden(2012)]{FarrarWorden2012}
C.R.~Farrar and K.~Worden.
\newblock \emph{Structural Health Monitoring: A Machine Learning Perspective}.
\newblock Wiley, Chichester, 2012.
\newblock \doi{10.1002/9781118443118}.

\bibitem[Fedorov(1972)]{Fedorov1972}
V.V.~Fedorov.
\newblock \emph{Theory of Optimal Experiments}, volume~12 of \emph{Probability
  and Mathematical Statistics}.
\newblock Academic Press, New York, 1972.

\bibitem[Giles and Pierce(2000)]{Giles2000}
M.B.~Giles and N.A.~Pierce.
\newblock An introduction to the adjoint approach to design.
\newblock \emph{Flow, Turbulence and Combustion}, 65\penalty0 (3--4):\penalty0
  393--415, 2000.
\newblock \doi{10.1023/A:1011430410075}.

\bibitem[Haber et~al.(2010)Haber, Horesh, and Tenorio]{Haber2010}
E.~Haber, L.~Horesh, and L.~Tenorio.
\newblock Numerical methods for the design of large-scale nonlinear discrete
  ill-posed inverse problems.
\newblock \emph{Inverse Problems}, 26\penalty0 (2):\penalty0 025002, 2010.
\newblock \doi{10.1088/0266-5611/26/2/025002}.

\bibitem[Hinze et~al.(2009)Hinze, Pinnau, Ulbrich, and Ulbrich]{HinzeEtAl2009}
M.~Hinze, R.~Pinnau, M.~Ulbrich, and S.~Ulbrich.
\newblock \emph{Optimization with {PDE} Constraints}, volume~23 of
  \emph{Mathematical Modelling: Theory and Applications}.
\newblock Springer, Dordrecht, 2009.
\newblock \doi{10.1007/978-1-4020-8839-1}.

\bibitem[Huan and Marzouk(2013)]{Huan2013}
X.~Huan and Y.M.~Marzouk.
\newblock Simulation-based optimal {Bayesian} experimental design for nonlinear
  systems.
\newblock \emph{Journal of Computational Physics}, 232\penalty0 (1):\penalty0
  288--317, 2013.
\newblock \doi{10.1016/j.jcp.2012.08.013}.

\bibitem[Joshi and Boyd(2009)]{JoshiBoyd2009}
S.~Joshi and S.~Boyd.
\newblock Sensor selection via convex optimization.
\newblock \emph{IEEE Transactions on Signal Processing}, 57\penalty0
  (2):\penalty0 451--462, 2009.
\newblock \doi{10.1109/TSP.2008.2007095}.

\bibitem[Kaltenbacher et~al.(2008)Kaltenbacher, Neubauer, and
  Scherzer]{KaltenbacherNeubauerScherzer2008}
B.~Kaltenbacher, A.~Neubauer, and O.~Scherzer.
\newblock \emph{Iterative Regularization Methods for Nonlinear Ill-Posed
  Problems}, volume~6 of \emph{Radon Series on Computational and Applied
  Mathematics}.
\newblock Walter de Gruyter, Berlin, 2008.
\newblock \doi{10.1515/9783110208276}.

\bibitem[Kammer(1991)]{Kammer1991}
D.C.~Kammer.
\newblock Sensor placement for on-orbit modal identification and correlation of
  large space structures.
\newblock \emph{Journal of Guidance, Control, and Dynamics}, 14\penalty0
  (2):\penalty0 251--259, 1991.
\newblock \doi{10.2514/3.20635}.

\bibitem[Lions(1971)]{Lions1971}
J.-L.~Lions.
\newblock \emph{Optimal Control of Systems Governed by Partial Differential
  Equations}, volume 170 of \emph{Grundlehren der mathematischen
  Wissenschaften}.
\newblock Springer, Berlin, 1971.

\bibitem[Madhavan et~al.(2026)Madhavan, Alexanderian, Saibaba, {van Bloemen
  Waanders}, and White]{Madhavan2025}
M.~Madhavan, A.~Alexanderian, A.K.~Saibaba, B.~{van Bloemen Waanders}, and
  R.D.~White.
\newblock A control-oriented approach to optimal sensor placement.
\newblock \emph{SIAM/ASA Journal on Uncertainty Quantification}, 14\penalty0
  (2):\penalty0 711--741, 2026.
\newblock \doi{10.1137/25M1733537}.

\bibitem[Mattuschka et~al.(2026)Mattuschka, {An der Lan}, von Danwitz, Wolff,
  and Popp]{Mattuschka2026}
M.~Mattuschka, N.~{An der Lan}, M.~von Danwitz, D.~Wolff, and A.~Popp.
\newblock Goal-oriented optimal sensor placement for {PDE}-constrained inverse
  problems in crisis management.
\newblock \emph{Computer Assisted Methods in Engineering and Science},
  33\penalty0 (2):\penalty0 147--170, 2026.
\newblock \doi{10.24423/cames.2026.1887}.

\bibitem[Neitzel et~al.(2019)Neitzel, Pieper, Vexler, and Walter]{Neitzel2019}
I.~Neitzel, K.~Pieper, B.~Vexler, and D.~Walter.
\newblock A sparse control approach to optimal sensor placement in
  {PDE}-constrained parameter estimation problems.
\newblock \emph{Numerische Mathematik}, 143\penalty0 (4):\penalty0 943--984,
  2019.
\newblock \doi{10.1007/s00211-019-01073-3}.

\bibitem[Newmark(1959)]{Newmark1959}
N.M.~Newmark.
\newblock A method of computation for structural dynamics.
\newblock \emph{Journal of the Engineering Mechanics Division}, 85\penalty0
  (3):\penalty0 67--94, 1959.
\newblock \doi{10.1061/JMCEA3.0000098}.

\bibitem[Papadimitriou(2004)]{Papadimitriou2004}
C.~Papadimitriou.
\newblock Optimal sensor placement methodology for parametric identification of
  structural systems.
\newblock \emph{Journal of Sound and Vibration}, 278\penalty0 (4--5):\penalty0
  923--947, 2004.
\newblock \doi{10.1016/j.jsv.2003.10.063}.

\bibitem[Papadimitriou et~al.(2000)Papadimitriou, Beck, and
  Au]{PapadimitriouBeck2000}
C.~Papadimitriou, J.L.~Beck, and S.-K.~Au.
\newblock Entropy-based optimal sensor location for structural model updating.
\newblock \emph{Journal of Vibration and Control}, 6\penalty0 (5):\penalty0
  781--800, 2000.
\newblock \doi{10.1177/107754630000600508}.

\bibitem[Pathiraja et~al.(2026)Pathiraja, Schillings, and
  Wacker]{Pathiraja2026}
S.~Pathiraja, C.~Schillings, and P.~Wacker.
\newblock An optimal experimental design approach to sensor placement in
  continuous stochastic filtering.
\newblock \emph{Statistics and Computing}, 36\penalty0 (3):\penalty0 102, 2026.
\newblock \doi{10.1007/s11222-026-10855-3}.

\bibitem[Rao(1945)]{Rao1945}
C.R.~Rao.
\newblock Information and accuracy attainable in the estimation of statistical
  parameters.
\newblock \emph{Bulletin of the Calcutta Mathematical Society}, 37\penalty0
  (3):\penalty0 81--91, 1945.

\bibitem[Tan and Zhang(2020)]{TanZhang2020}
Y.~Tan and L.~Zhang.
\newblock Computational methodologies for optimal sensor placement in
  structural health monitoring: A review.
\newblock \emph{Structural Health Monitoring}, 19\penalty0 (4):\penalty0
  1287--1308, 2020.
\newblock \doi{10.1177/1475921719877579}.

\bibitem[Uci{\'n}ski(2005)]{Ucinski2005}
D.~Uci{\'n}ski.
\newblock \emph{Optimal Measurement Methods for Distributed Parameter System
  Identification}.
\newblock CRC Press, Boca Raton, FL, 2005.
\newblock \doi{10.1201/9780203026786}.

\bibitem[Udwadia(1994)]{Udwadia1994}
F.E.~Udwadia.
\newblock Methodology for optimum sensor locations for parameter identification
  in dynamic systems.
\newblock \emph{Journal of Engineering Mechanics}, 120\penalty0 (2):\penalty0
  368--390, 1994.
\newblock \doi{10.1061/(ASCE)0733-9399(1994)120:2(368)}.

\bibitem[Wang et~al.(1992)Wang, Navon, {Le Dimet}, and Zou]{WangNavon1992}
Z.~Wang, I.M.~Navon, F.X.~{Le Dimet}, and X.~Zou.
\newblock The second order adjoint analysis: Theory and applications.
\newblock \emph{Meteorology and Atmospheric Physics}, 50\penalty0
  (1--3):\penalty0 3--20, 1992.
\newblock \doi{10.1007/BF01025501}.

\bibitem[Wu et~al.(2023)Wu, O'Leary-Roseberry, Chen, and Ghattas]{Wu2023}
K.~Wu, T.~O'Leary-Roseberry, P.~Chen, and O.~Ghattas.
\newblock Large-scale {Bayesian} optimal experimental design with
  derivative-informed projected neural network.
\newblock \emph{Journal of Scientific Computing}, 95\penalty0 (1):\penalty0 30,
  2023.
\newblock \doi{10.1007/s10915-023-02145-1}.

\bibitem[Yi and Li(2012)]{YiLi2012}
T.-H.~Yi and H.-N.~Li.
\newblock Methodology developments in sensor placement for health monitoring of
  civil infrastructures.
\newblock \emph{International Journal of Distributed Sensor Networks},
  8\penalty0 (8):\penalty0 612726, 2012.
\newblock \doi{10.1155/2012/612726}.

\end{thebibliography}

\end{document}